\documentclass[11pt,letterpaper]{article}

\usepackage[margin=1in]{geometry}
\usepackage{amssymb,mathtools,amsthm}
\usepackage{booktabs,array,enumitem,microtype,graphicx}
\usepackage[section]{algorithm}
\usepackage[hidelinks]{hyperref}

\numberwithin{equation}{section}
\newtheorem{theorem}{Theorem}[section]
\newtheorem{proposition}[theorem]{Proposition}
\newtheorem{lemma}[theorem]{Lemma}
\newtheorem{corollary}[theorem]{Corollary}
\theoremstyle{definition}
\newtheorem{example}[theorem]{Example}
\theoremstyle{remark}
\newtheorem{remark}[theorem]{Remark}

\newcommand{\email}[1]{\href{mailto:#1}{\nolinkurl{#1}}}
\newcommand{\headers}[2]{} % Ignore the SIAM running heads.
\newenvironment{keywords}
{\par\smallskip\noindent\textbf{Keywords. }\ignorespaces}{\par}
\newenvironment{MSCcodes}
{\par\smallskip\noindent\textbf{2020 Mathematics Subject Classification. }%
	\ignorespaces}{\par}
\date{}

\newcommand{\T}{\operatorname{UT}}
\newcommand{\U}{\operatorname{UP}}
\newcommand{\CP}{\operatorname{CP}}
\newcommand{\ut}{\mathfrak{ut}}
\newcommand{\R}{\mathbb R}
\newcommand{\W}{\mathcal W}
\newcommand{\w}{\boldsymbol w}
\renewcommand{\v}{\boldsymbol v}
\newcommand{\A}{\mathbb A}
\newcommand{\B}{\mathbb B}

\DeclareMathOperator{\tr}{tr}
\DeclareMathOperator{\diag}{diag}
\DeclareMathOperator{\spec}{spec}
\DeclareMathOperator{\id}{Id}

\newcommand{\J}{\mathcal J}
\newcommand{\FL}{\mathcal F_L}
\newcommand{\FR}{\mathcal F_R}
\newcommand{\FS}{\mathcal F_S}

\newcommand{\LL}{\mathcal L}

\title{Computing the Algebraic Wasserstein Mean
	on Upper Triangular Matrices}

\author{%
	Huajun Huang%
	\thanks{Department of Mathematics and Statistics,
		Auburn University, Auburn, AL 36849, USA
		(\email{huanghu@auburn.edu}).}
	\and
	Sejong Kim%
	\thanks{Department of Mathematics,
		Chungbuk National University, Cheongju 28644, Korea
		(\email{skim@chungbuk.ac.kr}).}
}

\headers{Computing triangular Wasserstein means}
{H. Huang and S. Kim}

\hypersetup{
	pdftitle={Computing the Algebraic Wasserstein Mean
		on Upper Triangular Matrices},
	pdfauthor={Huajun Huang and Sejong Kim},
	pdfsubject={Structured computation, conditioning,
		and global convergence},
	pdfkeywords={Wasserstein mean, upper triangular matrices,
		flag-preserving operators, fixed-point iteration}
}

\begin{document}

\maketitle

\begin{abstract}
For real upper triangular matrices with positive diagonal, we solve the algebraic equation
for the Bures--Wasserstein mean by eliminating one superdiagonal at a time. The diagonal
of the mean is explicit. At each subsequent entry the equation is linear in the unknown,
with a strictly positive coefficient even when diagonal entries coincide. For nonnegative
weights of sum one, the recursion proves existence, uniqueness, and real-analytic
dependence on the inputs and weights, and gives an algorithm that computes the mean of $m$
matrices of order $n$ in $O(mn^3)$ operations and $O(mn^2)$ storage. The computed square
roots also serve in a linearized solve of the same complexity and in the construction of
explicit input perturbations for which a computed mean is exact. We give a local a
posteriori bound for the forward error. Two alternatives to elimination, the Picard and
projection iterations, converge from every starting matrix in the group. Their derivative
spectra depend only on the weights and the input diagonals. The projection iteration has
strictly smaller spectral radius and terminates in finitely many steps when the diagonals
of the positive-weight inputs are proportional. In contrast, the error associated with a
small residual can grow with the off-diagonal entries even when both spectra stay fixed.
\end{abstract}



\section{Introduction}\label{sec:intro}
Given upper triangular matrices with positive diagonal entries,
does the Bures--Wasserstein barycenter equation have a unique
solution in the same class? If so, can one compute it directly?
In the setting of positive definite matrices the
equation comes from a least squares problem. Its metric has its origins in the work of
Bures~\cite{Bures1969} and Uhlmann~\cite{Uhlmann1976}. The distance between centered
Gaussian laws can be written in terms of their covariance
matrices~\cite{DowsonLandau1982,Gelbrich1990}: for positive definite $A$ and $B$ its
square is
\[
 d_{\rm BW}(A,B)^2=\tr A+\tr B
                 -2\tr(A^{1/2}BA^{1/2})^{1/2}.
\]
For weights in the closed simplex
\begin{equation}\label{eq:weights}
 \Delta_m=\{\w=(w_1,\ldots,w_m)\in\R^m:
                 w_i\ge0,\ \sum_iw_i=1\},
\end{equation}
the unique minimizer of $\sum_iw_id_{\rm BW}(X,A_i)^2$ over positive definite $X$ is the
covariance matrix of the weighted barycenter of the centered Gaussians with covariances
$A_i$~\cite{AC}. This unique minimizer satisfies
\begin{equation}\label{eq:introBW}
 \sum_iw_i(A_i\#X^{-1})=I_n.
\end{equation}
Here, $\#$ denotes the matrix geometric mean. In its symmetric form the barycenter equation
can be rewritten as
\[
 X=\sum_iw_i(X^{1/2}A_iX^{1/2})^{1/2}.
\]
This is the equation used in the fixed-point method of
\'Alvarez-Esteban, del Barrio, Cuesta-Albertos, and Matr\'an~\cite{AE}.
For the matrix theory of this barycenter, see Bhatia, Jain, and
Lim~\cite{BJLdistance,BJLinequalities} and~\cite{GH,HK20}.

We consider~\eqref{eq:introBW} on the group
\[
 \T_n=\{A\in M_n(\R): A\text{ is upper triangular and }a_{pp}>0\}.
\]
Products and inverses in $\T_n$ have positive diagonal, so the principal square roots in
the equation exist. We define the mean by this equation; the positive definite
minimization problem does not enter its definition. One reason to work on $\T_n$ is that
its elements represent operators preserving a complete flag
\begin{equation}\label{eq:flag}
 \{0\}=V_0\subset V_1\subset\cdots\subset V_n=V,
 \qquad\dim V_p=p,
\end{equation}
and acting by positive scalars on its successive quotients. As we show below, the mean of
such operators is independent of the choice of adapted basis and restricts to the mean on
each consecutive subquotient.

Choi and Lim~\cite{CL} studied bivariate means on triangular matrices. Kim and
Mer~\cite{KM} solved the Wasserstein equation on the unipotent group, where every diagonal
entry is one. A scalar rescaling relates the constant-diagonal case to the unipotent case;
see~\cite{HKM} for means and iterations on that subgroup. Karcher and power means on the
full triangular group were studied in~\cite{HLK,HLP}. Here the diagonal entries of a
single input may vary with position, so a scalar rescaling no longer removes the diagonal
data.

Our starting point is the equivalent equation
\begin{equation}\label{eq:introleft}
 X=\FL(X):=\sum_iw_i(A_iX)^{1/2}.
\end{equation}
Its diagonal entries give $x_{pp}=(\sum_iw_i\sqrt{a_{i,p}})^2$, where
$a_{i,p}=(A_i)_{pp}$. With this diagonal fixed, the equation for each $p<q$ has the form
\[
 \FL(X)_{pq}=\lambda_{pq}x_{pq}+f_{pq}(X_{<q-p}),
 \qquad 0<\lambda_{pq}<1,
\]
where $X_{<r}$ comprises the diagonal and the first $r-1$ superdiagonals. A classical
square-root recurrence computes the entries of $R$ from a given right-hand side
$R^2=B$~\cite{BH,Higham}. Here all $m$ right-hand sides $R_i^2=A_iX$ contain the same
unknown $X$. The additional equation $X=\sum_iw_iR_i$ eliminates the current root entries
and leaves the positive divisor $1-\lambda_{pq}$.

This elimination proves existence, uniqueness, and real-analytic dependence, including a
local extension at boundary weights: see Theorem~\ref{thm:existence}. It is also a direct
algorithm: Algorithm~\ref{alg:entry} computes $X$ and all $m$ roots in $O(mn^3)$
operations and $O(mn^2)$ storage. An already computed leading block can be extended by one
column without recomputing that block: see Theorem~\ref{thm:block}.

The numbers $\lambda_{pq}$ are also the eigenvalues of the Picard derivative on
perturbations with zero diagonal. We compare Picard iteration with the projection update
$K(Z)=\FL(Z)^2Z^{-1}$. Both converge from every starting matrix in $\T_n$: see
Theorem~\ref{thm:global} and Theorem~\ref{proj:global}. One projection update sets the diagonal
to that of the mean. Its derivative has smaller spectral radius, and if the diagonals of
the positive-weight inputs are proportional, the iteration terminates in exact arithmetic.
Example~\ref{proj:slow-example} shows why neither method has a uniform asymptotic factor
below one.

The iteration spectra depend only on diagonals and weights. Accuracy is a different
matter: in Example~\ref{ex:residualconditioning} the norm of the inverse residual
derivative grows without bound while the input-to-mean map is the identity.
Section~\ref{sec:numericalanalysis} gives a cubic-cost sensitivity solve, a local
forward-error certificate, and explicit triangular perturbations for which a computed
answer is exact. Section~\ref{sec:comparison} distinguishes measured agreement with a
double-precision reference from error against an exact solution.
Appendix~\ref{sec:examples} gives small examples for which the mean and its roots can be
checked by hand.

\section{Preliminaries and equivalent Wasserstein equations}\label{sec:prelim}
Let $\ut_n$ be the algebra of real upper triangular matrices, and let $\J_n$ be its ideal of strictly upper triangular matrices.
For $r\ge1$, $\J_n^r$ consists of matrices whose entries vanish whenever $q-p<r$. In particular, $\J_n^n=\{0\}$. All weights belong to $\Delta_m$ as defined in~\eqref{eq:weights}. Since their sum is one, at least one weight is positive.  At a boundary point of $\Delta_m$, real analyticity means the existence of a local real-analytic extension to an open neighborhood in the affine hyperplane $\sum_{i=1}^m w_i=1$, jointly with the input variables.

We write $\A=(A_1,\ldots,A_m)$ for the tuple of input matrices. The problem data are the pair $(\w,\A)$. All limits are in any fixed matrix norm.

\subsection{Triangular matrix functions}
For $A\in\T_n$, the principal logarithm belongs to $\ut_n$, and $A^t=\exp(t\log A)$ for
$t\in\R$. Both are real analytic in $A$. For triangular matrix functions and their
recurrences, see~\cite{Higham,Parlett,HLK}. We need only the square root, for which
equating entries in $R^2=B$ suffices.

\begin{lemma}\label{lem:sqrt}
If $B=(b_{pq})\in\T_n$, its principal square root $R=(r_{pq})$ is the unique member of $\T_n$ satisfying $R^2=B$. Its entries are
\begin{align}
 r_{pp}&=\sqrt{b_{pp}},\label{eq:sqrtdiag}\\
 r_{pq}&=\frac{b_{pq}-\sum_{p<\ell<q}r_{p\ell}r_{\ell q}}
 {r_{pp}+r_{qq}},\qquad p<q.\label{eq:sqrtrecur}
\end{align}
In particular, for $p<q$, $r_{pq}$ depends only on the consecutive principal block $B[p:q]$ and is affine in $b_{pq}$ when the other entries are fixed.
\end{lemma}
\begin{proof}
The diagonal equations give $r_{pp}=\sqrt{b_{pp}}$. For $p<q$ the two terms in
$(R^2)_{pq}$ that contain $r_{pq}$ have sum $(r_{pp}+r_{qq})r_{pq}$; the other terms
involve only earlier superdiagonals. Division by $r_{pp}+r_{qq}>0$
gives~\eqref{eq:sqrtrecur}. The recursion constructs a unique triangular root with
positive diagonal, hence the principal root. Only indices between $p$ and $q$ enter the
recursion.
\end{proof}
In particular, the divisor is a sum even when $b_{pp}=b_{qq}$. Repeated diagonal entries
require no separate treatment.

\subsection{The geometric mean and the barycenter equation}
For $A,B\in\T_n$, define the geometric mean
\begin{equation}\label{eq:sharp}
 A\# B=A^{1/2}(A^{-1/2}BA^{-1/2})^{1/2}A^{1/2}.
\end{equation}
By \cite[Theorem 2.4]{HLK},
$A\#B$ is the unique solution $Z\in\T_n$ of $ZA^{-1}Z=B$ and
\begin{equation} \label{eq:geometric formulas}
 A\#B =B\#A =A(A^{-1}B)^{1/2}
=(AB^{-1})^{1/2}B.
\end{equation}

For $\w\in\Delta_m$, a weighted sum of matrices in $\T_n$ again has positive diagonal. Thus each of the maps $\FL$, $\FR$, and $\FS$ introduced in the next proposition is globally defined on $\T_n$.

\begin{proposition}\label{prop:equations}
For $X\in\T_n$, the following four equations are equivalent:
\begin{align}
I_n =&\sum_iw_i(A_i\#X^{-1}), \label{eq:main}\\
X=&\FL(X):=\sum_iw_i(A_iX)^{1/2},\label{eq:FL}\\
X=&\FR(X):=\sum_iw_i(XA_i)^{1/2},\label{eq:FR}\\
X=&\FS(X):=\sum_iw_i(X^{1/2}A_iX^{1/2})^{1/2}.\label{eq:FS}
\end{align}
\end{proposition}

\begin{proof}
By \eqref{eq:geometric formulas},
\[
 A_i\#X^{-1}=(A_iX)^{1/2}X^{-1}
 =X^{-1}(XA_i)^{1/2}.
\]
Multiplication on the right or left by $X$ proves the first two equivalences. Symmetry of $\#$ also gives
\[
 A_i\#X^{-1}
 =X^{-1/2}(X^{1/2}A_iX^{1/2})^{1/2}X^{-1/2},
\]
which proves the remaining equivalence.
\end{proof}
We use~\eqref{eq:FL} for the rest of the paper. Its left products $A_iX$ make the unknown
entry $x_{pq}$ appear with coefficient $(A_i)_{pp}$ in $(A_iX)_{pq}$.

\section{Existence, uniqueness, and analyticity}\label{sec:exist}

\subsection{Unique solvability and the prescribed diagonal fiber}
Fix $\w\in\Delta_m$ and $A_1,\ldots,A_m\in\T_n$. For each diagonal position $p$, put
\begin{equation}\label{eq:diagonalnotation}
	a_{i,p}=(A_i)_{pp},\qquad
	s_p=\sum_iw_i\sqrt{a_{i,p}},\qquad
	d_p=s_p^2,\qquad
	b_{i,p}=s_p\sqrt{a_{i,p}}.
\end{equation}
The $(p,p)$ equation is $x_{pp}=s_p\sqrt{x_{pp}}$. Since $x_{pp}>0$, its only admissible
solution is $d_p$; the corresponding root $(A_iX)^{1/2}$ then has diagonal entry
$b_{i,p}$.

With the diagonal fixed, Lemma~\ref{lem:sqrt} makes $\FL(X)_{pq}$ affine in $x_{pq}$ once
the preceding superdiagonals are known. Write
\begin{equation}\label{eq:lambdatheta}
	\lambda_{pq}
	=\sum_iw_i\frac{a_{i,p}}{b_{i,p}+b_{i,q}},
	\qquad
	\theta_{pq}=1-\lambda_{pq},
	\qquad p<q.
\end{equation}
The coefficient of $x_{pq}$ in $\FL(X)_{pq}$ is $\lambda_{pq}$. To solve the fixed-point
equation we must divide by $\theta_{pq}$. The identity below expresses this divisor as a
sum of positive terms over the inputs of positive weight.

\begin{lemma} \label{lem:positive}
For every $p<q$,
\begin{equation}\label{eq:theta}
 0<\lambda_{pq}<1,\qquad
 \theta_{pq}=\frac{s_q}{s_p}\sum_iw_i
 \frac{\sqrt{a_{i,p}a_{i,q}}}{b_{i,p}+b_{i,q}}>0.
\end{equation}
\end{lemma}
\begin{proof}
Since $\sum_iw_i\sqrt{a_{i,p}}/s_p=1$, subtraction of the summands in~\eqref{eq:lambdatheta} gives
\[
 \frac{\sqrt{a_{i,p}}}{s_p}
 -\frac{a_{i,p}}{s_p\sqrt{a_{i,p}}+s_q\sqrt{a_{i,q}}}
 =\frac{s_q}{s_p}
 \frac{\sqrt{a_{i,p}a_{i,q}}}{b_{i,p}+b_{i,q}}.
\]
Taking the weighted sum proves~\eqref{eq:theta}. At least one weight is positive, so both
this sum and the one defining $\lambda_{pq}$ are strictly positive.
\end{proof}

\begin{theorem}[Existence, uniqueness, and analytic dependence]\label{thm:existence}
For $\A=(A_i)_{i=1}^{m}\in(\T_n)^{m}$ and $\w\in\Delta_m$, the Wasserstein equation~\eqref{eq:main} has a unique solution in $\T_n$. Denote it by $\W(\w;\A)$. Its diagonal is
\begin{equation}\label{eq:diagW}
 \W(\w;\A)_{pp}=\left(\sum_iw_i\sqrt{a_{i,p}}\right)^2.
\end{equation}
The mean depends real analytically on the entries of the input matrices and on the weights jointly. At each boundary weight this assertion means a local real-analytic extension in the affine hyperplane $\sum_iw_i=1$. Repeated diagonal entries and zero weights are allowed.
\end{theorem}
\begin{proof}
We solve~\eqref{eq:FL} simultaneously with the equations $R_i^2=A_iX$, where $R_i\in\T_n$. Their diagonal entries must be
\[
 x_{pp}=d_p,\qquad (R_i)_{pp}=b_{i,p}.
\]
Suppose all entries of $X$ and $R_i$ with $q-p<r$ have already been determined. For a pair $p<q$ with $q-p=r$, define the known quantity
\begin{equation}\label{eq:hdef}
 h_{i,pq}=(A_i)_{pq}d_q
 +\sum_{p<\ell<q}(A_i)_{p\ell}x_{\ell q}
 -\sum_{p<\ell<q}(R_i)_{p\ell}(R_i)_{\ell q}.
\end{equation}
By~\eqref{eq:sqrtrecur},
\begin{equation}\label{eq:Rentry}
 (R_i)_{pq}=
 \frac{a_{i,p}x_{pq}+h_{i,pq}}{b_{i,p}+b_{i,q}}.
\end{equation}
The $(p,q)$ entry of $X=\sum_iw_iR_i$ is therefore
\[
 \theta_{pq}x_{pq}
 =\sum_iw_i\frac{h_{i,pq}}{b_{i,p}+b_{i,q}}.
\]
Lemma~\ref{lem:positive} determines a unique value:
\begin{equation}\label{eq:direct}
 x_{pq}=\frac1{\theta_{pq}}
 \sum_iw_i\frac{h_{i,pq}}{b_{i,p}+b_{i,q}}.
\end{equation}
Equation~\eqref{eq:Rentry} now gives each $(R_i)_{pq}$. Induction yields $R_i^2=A_iX$ and
$X=\sum_iw_iR_i$ in every entry. The prescribed diagonals identify the $R_i$ as principal
square roots and put $X$ in $\T_n$. At no step was there a choice, which proves
uniqueness.

The only square roots taken by this construction are those of positive input diagonal
entries. All divisors remain positive in a neighborhood of $(\w,\A)$ in
$\{\sum_i w_i=1\} \times \T_n^m$. The same formulas thus give the claimed analytic extension, also when some $w_i=0$.
\end{proof}

Throughout the paper, write
\begin{equation}\label{eq:fiber}
 D_*=\diag(d_1,\ldots,d_n)=\diag\W(\w;\A),\qquad
 \mathcal E_{D_*}=\{X\in\T_n:\diag X=D_*\},
\end{equation}
for the prescribed diagonal and the set of matrices with this diagonal. Once the input
diagonals and weights are fixed, all divisors in~\eqref{eq:Rentry} and~\eqref{eq:direct}
are constants. The entries of the mean are therefore polynomials in the strictly upper triangular entries of the $A_i$.

\begin{proposition}\label{prop:polynomial}
	Fix the input diagonals and the weights. Every entry $x_{pq}$ of $\W(\w;\A)$ is a polynomial in the strictly upper triangular input entries, of ordinary degree at most $q-p$. Give each variable $(A_i)_{uv}$ weight $v-u$. Then $x_{pq}$ is weighted homogeneous of weight $q-p$.
\end{proposition}

\begin{proof}
	The coefficients $d_p,b_{i,p},\theta_{pq}$ depend only on the fixed diagonals and weights. Apply induction to~\eqref{eq:hdef}--\eqref{eq:direct}. The term $(A_i)_{pq}d_q$ has weight $q-p$, and every product in the two sums has weight $(\ell-p)+(q-\ell)=q-p$. The same induction applies to the root entries. Since each strictly upper triangular input variable has weight at least one, the ordinary degree cannot exceed $q-p$.
\end{proof}

\subsection{First-order perturbation formula}

We first fix the input matrices and weights and differentiate the residual with respect to its matrix argument. Put $X=\W(\w;\A)$ and
$R_i=(A_iX)^{1/2}$. The residual
\[
 \mathcal R(Y)=Y-\FL(Y)
\]
vanishes at $Y=X$.

Given $B\in\T_n$, $R=B^{1/2}$, and $E\in\ut_n$, the derivative $D\sqrt{\phantom B}(B)[E]$ is the unique solution $V\in\ut_n$ of
\begin{equation}\label{eq:frechetsqrt}
	RV+VR=E.
\end{equation}
Indeed, differentiating $R^2=B$ gives this equation, and every diagonal coefficient $r_{pp}+r_{qq}$ of the associated triangular Sylvester operator is positive.

Define the Sylvester operators
\[
\mathcal S_i(V)=R_iV+VR_i,\qquad V\in\ut_n.
\]
Each $\mathcal S_i$ is invertible because the diagonal entries
of $R_i$ are positive. The square-root derivative formula
\eqref{eq:frechetsqrt} gives
\begin{equation}\label{eq:linearoperator}
	\LL(H):=D\mathcal R(X)[H]
	=H-\sum_iw_i\mathcal S_i^{-1}(A_iH).
\end{equation}
Now perturb each $A_i$ in direction $E_i$ and each $w_i$ in direction $\eta_i$.
Since the residual vanishes at the mean, its total derivative gives a linear equation
for the first variation $H$ of the mean. The two terms on the right of~\eqref{eq:sensitivity}
come from the matrix and weight perturbations, respectively.

\begin{proposition}
	\label{prop:derivative}
	The operator $\LL:\ut_n\to\ut_n$ is invertible. In coordinates
	ordered by increasing superdiagonal, it is triangular with
	diagonal coefficients $1/2$ on the diagonal coordinates and
	$\theta_{pq}$ on the $(p,q)$ coordinates, $p<q$.
	
	Let $E_1,\ldots,E_m\in\ut_n$ and
	$\boldsymbol\eta=(\eta_1,\ldots,\eta_m)\in\R^m$, with
	$\sum_i\eta_i=0$. Then
	\[
	\W\bigl(\w+\varepsilon\boldsymbol\eta;
	A_1+\varepsilon E_1,\ldots,A_m+\varepsilon E_m\bigr)
	=X+\varepsilon H+o(\varepsilon),
	\]
	where $H\in\ut_n$ is the unique solution of
	\begin{equation}\label{eq:sensitivity}
		\LL(H)
		=\sum_iw_i\mathcal S_i^{-1}(E_iX)
		+\sum_i\eta_iR_i.
	\end{equation}
	At boundary weights, the expansion is understood through the
	local analytic extension of the mean. For perturbations remaining
	in $\Delta_m$, it gives the corresponding feasible one-sided
	derivative.
\end{proposition}

\begin{proof}
	We first establish invertibility. For $H=(h_{pq})\in\ut_n$,
	let $V_i=\mathcal S_i^{-1}(A_iH)$, so that
	\[
	R_iV_i+V_iR_i=A_iH.
	\]
	Comparison of entries, successively by superdiagonal, shows that
	$(V_i)_{pq}$ depends only on $h_{pq}$ and coordinates of $H$
	on earlier superdiagonals. Its coefficient in $h_{pq}$ is
	\[
	\frac{a_{i,p}}{b_{i,p}+b_{i,q}}
	\quad(p<q),
	\qquad
	\frac{a_{i,p}}{2b_{i,p}}
	\quad(p=q).
	\]
	Consequently, $\LL$ is triangular in this coordinate ordering.
	Its diagonal-coordinate coefficients are $1/2$, since
	\[
	\sum_iw_i\frac{a_{i,p}}{2b_{i,p}}
	=\frac{1}{2s_p}\sum_iw_i\sqrt{a_{i,p}}
	=\frac12.
	\]
	Its remaining diagonal coefficients are
	$1-\lambda_{pq}=\theta_{pq}>0$ by
	Lemma~\ref{lem:positive}. Hence $\LL$ is invertible.
	
	For the perturbation formula, let
	$A_i(\varepsilon)=A_i+\varepsilon E_i$,
	$w_i(\varepsilon)=w_i+\varepsilon\eta_i$, and denote the
	corresponding mean by $X(\varepsilon)$.
	Analytic dependence ensures that $H=X'(0)$ exists.
	Put
	\[
	R_i(\varepsilon)
	=\bigl(A_i(\varepsilon)X(\varepsilon)\bigr)^{1/2},
	\qquad K_i=R_i'(0).
	\]
	Differentiating
	$R_i(\varepsilon)^2=A_i(\varepsilon)X(\varepsilon)$ gives
	\[
	\mathcal S_i(K_i)=E_iX+A_iH.
	\]
	Differentiating the defining equation
	$X(\varepsilon)=\sum_iw_i(\varepsilon)R_i(\varepsilon)$
	therefore yields
	\[
	H=\sum_iw_i\mathcal S_i^{-1}(E_iX+A_iH)
	+\sum_i\eta_iR_i.
	\]
	Collecting the terms involving $H$ proves
	\eqref{eq:sensitivity}. Its solution is unique by the
	invertibility of $\LL$.
\end{proof}

\section{Basic properties and spectral consequences}\label{sec:properties}

Two properties distinguish the changes of coordinates relevant here: triangular similarity
corresponds to changing an adapted basis, and restriction to a consecutive principal block
corresponds to passing to a subquotient of the flag.

\begin{theorem}[Basic properties] \label{thm:properties}
The mean $\W$ satisfies the following properties.
\begin{enumerate}[label=\textup{(P\arabic*)},leftmargin=*]
\item \emph{Commuting consistency:} if the inputs commute pairwise, then
\begin{equation}\label{eq:commuting}
 \W(\w;\A) = \left( \sum_i w_i A_i^{1/2} \right)^2.
\end{equation}
In particular, $\W(\w; A, \ldots, A) = A$.

\item \emph{Permutation invariance:} simultaneously permuting the inputs and their weights leaves the mean unchanged.

\item \emph{Repetition invariance:} replacing an input by several identical copies whose weights sum to its original weight leaves the mean unchanged.

\item \emph{Positive homogeneity:}
let $c_1,\ldots,c_m>0$ and put
\[
\gamma=\sum_{i=1}^m w_i\sqrt{c_i},
\qquad
v_i=\frac{w_i\sqrt{c_i}}{\gamma}.
\]
Then $\gamma>0$, $\boldsymbol v=(v_1,\ldots,v_m)\in\Delta_m$, and
\begin{equation}\label{eq:scaling}
	\W(\w;c_1A_1,\ldots,c_mA_m)
	=
	\gamma^2\W(\boldsymbol v;A_1,\ldots,A_m).
\end{equation}
In particular,
for $c>0$,
\[
 \W(\w;cA_1,\ldots,cA_m)=c\W(\w;\A).
\]

\item \emph{Similarity covariance:} for every invertible upper triangular $S$,
\[
 \W(\w;SA_1S^{-1},\ldots,SA_mS^{-1})=S\W(\w;\A)S^{-1}.
\]

\item \emph{Consecutive principal-block consistency:} for $1\le p\le q\le n$,
\[
 \W(\w;\A)[p:q]=\W(\w;A_1[p:q],\ldots,A_m[p:q]).
\]
In particular the mean respects direct sums of compatible blocks.

\item \emph{Diagonal and determinant formulas:} in the notation of~\eqref{eq:diagonalnotation},
\[
 \diag\W(\w;\A)=\diag(s_1^2,\ldots,s_n^2),\qquad
 \det\W(\w;\A)=\prod_{p=1}^n s_p^2.
\]

\item
 \emph{Zero-weight omission:}
if $S=\{i:w_i>0\}$, then
	\[
	\W(\w;A_1,\ldots,A_m)
	=\W\bigl((w_i)_{i\in S};(A_i)_{i\in S}\bigr),
	\]
	where the reduced weight vector belongs to $\Delta_{|S|}$. In particular, if $w_j=1$, then $\W(\w;\A)=A_j$.
\end{enumerate}
\end{theorem}

\begin{proof}
For (P1), put $R = \sum_i w_i A_i^{1/2}\in\T_n$. Each $A_i^{1/2}$ is a polynomial in $A_i$, so $R$ commutes with every input and $(A_i R^2)^{1/2} = A_i^{1/2} R$, both sides being upper triangular square roots of $A_iR^2$ with positive diagonal. Hence $\sum_i w_i (A_i R^2)^{1/2}=R^2$, that is, $R^2$ solves~\eqref{eq:FL}, and uniqueness gives~\eqref{eq:commuting}.
Properties (P2) and (P3) follow from the weighted sum defining the equation.

For (P4), let $Y = \W(\boldsymbol v; A_1, \ldots, A_m)$ and
$X = \gamma^2Y$. Then
\[
	\sum_i w_i(c_i A_i X)^{1/2}
	= \gamma \sum_i w_i \sqrt{c_i} (A_i Y)^{1/2}
	= \gamma^2 \sum_i v_i (A_i Y)^{1/2}
	= \gamma^2 Y = X.
\]
Uniqueness of the solution of~\eqref{eq:FL} proves~\eqref{eq:scaling}.

Similarity commutes with the principal square root, which proves (P5); conjugation by an invertible upper triangular matrix preserves the positive input diagonals even when $S$ itself has negative diagonal entries.

Restriction to a consecutive principal block is an algebra homomorphism on upper triangular matrices and commutes with the principal square root by Lemma~\ref{lem:sqrt}. Restricting the defining equation therefore proves (P6).
(P7) follows from Theorem~\ref{thm:existence} and the determinant formula for triangular matrices.
Finally, omitting zero-weight terms leaves~\eqref{eq:FL} unchanged, so uniqueness identifies the two means in (P8).
\end{proof}

For two upper triangular matrices $B,C$, the formula $(BC)_{pq}=\sum_{p\le j\le
q}b_{pj}c_{jq}$ explains the word \emph{consecutive} in (P6). Keeping indices $p,q$ but
deleting an intermediate $j$ can discard a nonzero summand. For instance, in
Example~\ref{ex:worked} the $(1,3)$ entry of the full mean is $85/32$, whereas
applying~\eqref{eq:direct} after restricting the inputs to indices $1,3$ gives $21/8$.

For the flag~\eqref{eq:flag}, (P5) makes the mean independent of the adapted basis, and
(P6) identifies its induced action on $V_q/V_{p-1}$ with the mean of the induced actions
there. In particular, extending a leading block adds just one unknown column;
Section~\ref{sec:block-recursion} gives the equation for it.

Let $\CP_n$ consist of the matrices in $\T_n$ with constant diagonal, and let $\U_n$ be
the subgroup with diagonal $I_n$. Applying (P4) gives the following reduction.

\begin{corollary} \label{prop:CP}
Suppose $A_i=c_iU_i\in\CP_n$, where $c_i>0$ and $U_i\in\U_n$. Let
\[
 \gamma =\sum_iw_i\sqrt{c_i},\qquad v_i=\frac{w_i\sqrt{c_i}}\gamma .
\]
Then $\gamma >0$ and $\boldsymbol v=(v_1,\ldots,v_m)\in\Delta_m$. Moreover,
\begin{equation}\label{eq:CPreduction}
 \W(\w;c_1U_1,\ldots,c_mU_m)=\gamma ^2\W(\boldsymbol v;U_1,\ldots,U_m).
\end{equation}
In particular, the restriction of $\W$ to $\U_n$ is the Wasserstein mean of Kim and Mer~\cite{KM}.
\end{corollary}

By the scalar arithmetic--geometric mean inequality, $s_p\ge\prod_i a_{i,p}^{w_i/2}$.
Squaring and multiplying over $p$ gives
	\begin{equation} \label{eq:Wass-det}
		\det \W(\w; \A) \geq \prod_{i=1}^{m} (\det A_{i})^{w_{i}},
	\end{equation}
with equality precisely when the inputs of positive weight have the same diagonal. For
positive definite inputs the corresponding inequality follows from strict concavity of
$\log\det$; see~\cite[Theorem~2.3]{HK20}.

The next example shows that $\W$ is not covariant under common left multiplication.
This distinguishes it from the Karcher and power means on upper triangular matrix groups in \cite{HLK, HLP}.
For two inputs $A$ and $B$ with equal weights, we abbreviate
\[
\W(A,B):=\W((1/2,1/2);A,B).
\]

\begin{example} \label{ex:leftcov}
Take equal weights and
\[
 A=\begin{bmatrix}1&0\\0&4\end{bmatrix},\quad
 B=\begin{bmatrix}4&0\\0&1\end{bmatrix},\quad
 S=\begin{bmatrix}1&1\\0&1\end{bmatrix}.
\]
By~\eqref{eq:commuting}, $\W(A,B)=\tfrac94 I_2$. For $SA,SB$ the same diagonal is
prescribed, but~\eqref{eq:direct} has $\theta_{12}=4/9$ and the equation
$(4/9)x_{12}=5/4$. Thus
\[
\W(SA,SB)
=\begin{bmatrix}9/4&45/16\\0&9/4\end{bmatrix}
\ne S\W(A,B).
\]
\end{example}

For two independently weighted tuples, the mean respects the full Cartesian product of the inputs.

\begin{theorem}\label{thm:tensor}
Let $\A=(A_i)_{i=1}^m\in(\T_{n_1})^m$, $\B=(B_j)_{j=1}^{\ell}\in(\T_{n_2})^{\ell}$, $\w\in\Delta_m$, and $\v\in\Delta_\ell$. Index the matrices $A_i\otimes B_j$ and weights $w_iv_j$ in the same order. Then
\begin{equation}\label{eq:tensor-product}
\W\bigl((w_iv_j)_{i,j};(A_i\otimes B_j)_{i,j}\bigr)
=\W(\w;\A)\otimes\W(\v;\B).
\end{equation}
\end{theorem}
\begin{proof}
Put $X=\W(\w;\A)$ and $Y=\W(\v;\B)$. The principal root of
$(A_iX)\otimes(B_jY)$ is $(A_iX)^{1/2}\otimes(B_jY)^{1/2}$, since the latter squares to that product and has positive diagonal. Its weighted sum over $i,j$ factors as $X\otimes Y$. Uniqueness proves the assertion.
\end{proof}

\section{Finite recursive algorithms}\label{sec:algorithms}
The recursion in Theorem~\ref{thm:existence} computes the entries of $X$ and $R_i$ in the
same order. Keeping the completed root entries is what makes the direct algorithm cubic.
We also show how to compute the last column of the mean when the leading blocks of the input matrices have already been averaged and their associated roots retained.

\subsection{An entrywise algorithm}

\begin{algorithm}[tbp]
	\caption{Entrywise recursion}
	\label{alg:entry}
	For $\w\in\Delta_m$ and $A_1,\ldots,A_m\in\T_n$, perform the following steps. Zero-weight inputs may be omitted before the computation.
	\begin{enumerate}[label=\textup{Step \arabic*.},leftmargin=*]
\item Compute $s_p,d_p,b_{i,p}$ from~\eqref{eq:diagonalnotation}. Initialize $X=\diag(d_p)$ and $R_i=\diag(b_{i,p})$.
\item For $r=1,\ldots,n-1$, visit each pair $(p,q)$ with $q-p=r$.
At each pair, compute $h_{i,pq}$ by~\eqref{eq:hdef} and $\theta_{pq}$ by its positive sum~\eqref{eq:theta}; then compute $x_{pq}$ by~\eqref{eq:direct} and store every $(R_i)_{pq}$ from~\eqref{eq:Rentry} before advancing to the next band.
\item Return $X$; retain the arrays $R_i$ if sensitivities or backward errors are required.

\end{enumerate}
\end{algorithm}

At a fixed superdiagonal the pairs $(p,q)$ may be processed in any order: none of the sums
in~\eqref{eq:hdef} uses a different entry on that band.

\begin{proposition} \label{prop:cost}
Algorithm~\ref{alg:entry} uses $O(mn^3)$ arithmetic operations and $O(mn^2)$ storage, including the stored square roots $R_i$.
\end{proposition}
\begin{proof}
For each pair $p<q$ and each input $i$, the two sums in~\eqref{eq:hdef} contain $q-p-1$ terms. The total number of such terms is bounded by a constant multiple of
\[
 m\sum_{r=1}^{n-1}(n-r)r=O(mn^3).
\]
The remaining work at each entry is $O(m)$, and $m$ triangular root arrays require $O(mn^2)$ storage.
\end{proof}
Computing $\theta_{pq}$ from the positive sum~\eqref{eq:theta} avoids the subtraction
$1-\lambda_{pq}$ when $\lambda_{pq}$ is close to one. The signed sums in~\eqref{eq:hdef}
can still cancel. Section~\ref{sec:numericalanalysis} uses the stored roots to assess the
resulting defects.

\subsection{A recursive block extension}\label{sec:block-recursion}
Suppose the mean has been computed on a leading block of order $n-1$. Write
\begin{equation}\label{eq:blockdata}
 A_i=\begin{bmatrix}B_i&c_i\\0&a_i\end{bmatrix},\qquad
 X=\begin{bmatrix}U&u\\0&d\end{bmatrix},
\end{equation}
where $U=\W(\w;B_1,\ldots,B_m)$, $s=\sum_iw_i\sqrt{a_i}$, and $d=s^2$. Put
\[
 Q_i=(B_iU)^{1/2},\qquad \delta_i=s\sqrt{a_i},\qquad
 K_i=(Q_i+\delta_i I_{n-1})^{-1}.
\]

\begin{theorem}[Block recursion]\label{thm:block}
The last column $u$ of the mean in~\eqref{eq:blockdata} is the unique solution of
\begin{equation}\label{eq:blocksolve}
 \left(I_{n-1}-\sum_iw_iK_iB_i\right)u
 =d\sum_iw_iK_ic_i.
\end{equation}
The coefficient matrix is upper triangular with diagonal entries $\theta_{p,n}>0$, $1\le p<n$.
\end{theorem}

\begin{proof}
Write
\[
 (A_iX)^{1/2}=\begin{bmatrix}Q_i&v_i\\0&\delta_i\end{bmatrix}.
\]
Squaring gives $(Q_i+\delta_iI)v_i=B_iu+c_id$, so $v_i=K_i(B_iu+c_id)$. The equality $u=\sum_iw_iv_i$ is exactly~\eqref{eq:blocksolve}. The $p$th diagonal entry of $K_iB_i$ is $a_{i,p}/(b_{i,p}+b_{i,n})$. Thus the diagonal of the coefficient matrix is $\theta_{p,n}$ and it is nonsingular.
\end{proof}

For a partition into two consecutive blocks, write $B_i,D_i$ for the diagonal blocks of
$A_i$ and $C_i$ for its upper right block. Write $U,V,Z$ for the corresponding blocks of
$X$, with $Z$ upper right. Squaring the block root gives a Sylvester equation for its
upper right block $Z_i$:
\[
 (B_iU)^{1/2}Z_i+Z_i(D_iV)^{1/2}=B_iZ+C_iV.
\]
Couple these equations by $Z=\sum_iw_iZ_i$. Eliminating the entries of the $Z_i$ in
increasing order of their superdiagonal in the full matrix again gives divisors
$\theta_{pq}$.

\begin{remark} \label{rem:blockcost}
The block formula is an extension principle, rather than an automatic
reduction in asymptotic cost. At a block of order $k$, explicitly forming
each product $(Q_i+\delta_iI)^{-1}B_i$ by triangular solves with $k$
right-hand sides costs $O(mk^3)$ operations. Repeating this at all block
sizes can therefore cost $O(mn^4)$, even when earlier root blocks are
retained. An inverse need not be formed.

Instead, retain $Q_i$ and solve the coupled equations
\[
 (Q_i+\delta_iI)v_i=B_i u+dc_i,\qquad u=\sum_iw_i v_i,
\]
from the bottom coordinate upward. The scalar coefficient at each
coordinate is the corresponding $\theta_{pq}>0$ in the enlarged matrix.
Every coordinate then requires $O(mk)$ work, so an extension costs
$O(mk^2)$ and all extensions together cost $O(mn^3)$.
This is the entrywise recursion organized by columns. A block
implementation may improve use of matrix kernels, but the formula
alone does not give a lower arithmetic order than Algorithm~\ref{alg:entry}.
\end{remark}

\subsection{Finite correction schemes}\label{sec:finite-correction}

The affine dependence on each  entry above the diagonal gives a normalized residual
correction that recovers successive superdiagonals exactly.
It can be applied either one superdiagonal at a time or
simultaneously to all strictly upper triangular entries.

Recall the prescribed diagonal $D_*$ and the fiber $\mathcal E_{D_*}$
from~\eqref{eq:fiber}.
On this fiber, the square-root recurrence gives
\begin{equation}\label{eq:affineband}
	\FL(X)_{pq}
	=\lambda_{pq}x_{pq}+f_{pq}(X_{<q-p}),
	\qquad p<q,
\end{equation}
where $X_{<r}$ denotes the diagonal and the first $r-1$
superdiagonals. The input matrices and weights are fixed
throughout. Since $\theta_{pq}=1-\lambda_{pq}>0$, define
\begin{equation}\label{eq:normalized}
	\mathcal N(X)_{pp}=d_p,\qquad
	\mathcal N(X)_{pq}
	=x_{pq}+\frac{\FL(X)_{pq}-x_{pq}}{\theta_{pq}},
	\qquad p<q.
\end{equation}

\begin{theorem}\label{thm:finite}
Let $X^{(0)}\in\mathcal E_{D_*}$. At stage $r=1,\ldots,n-1$, use either of the following schedules:
\begin{enumerate}[label=\textup{(\roman*)},leftmargin=*]
\item replace only the entries on superdiagonal $r$ by those of $\mathcal N(X^{(r-1)})$, retaining all other entries;
\item set $X^{(r)}=\mathcal N(X^{(r-1)})$, updating every superdiagonal simultaneously.
\end{enumerate}
For either schedule, $X^{(r)}$ agrees with the mean through superdiagonal $r$. In particular, $X^{(n-1)}=\W(\w;\A)$ in exact arithmetic.
\end{theorem}
\begin{proof}
Equations~\eqref{eq:affineband} and~\eqref{eq:normalized} give
$\mathcal N(X)_{pq}=f_{pq}(X_{<q-p})/\theta_{pq}$. Once the earlier bands are correct, this is the exact mean entry. In (i) those bands are retained; in (ii) recomputing them returns the same values. Induction from the prescribed diagonal proves the result.
\end{proof}

\begin{remark} \label{rem:diagnosticcost}
A full evaluation of $\FL$ using triangular multiplication and
square-root recurrences costs $O(mn^3)$. Repeating it at all $n-1$
finite stages gives $O(mn^4)$ work. In the bandwise schedule the
completed root bands can instead be retained and only the current
band evaluated; this recovers the cubic entrywise construction.
The simultaneous schedule with full evaluations remains quartic.
Optional full residual histories can also add quartic diagnostic
work to an otherwise cubic finite solve.
The arithmetic cost of the two iterative alternatives is discussed
in Section~\ref{sec:implementation}, after both iterations have been
introduced.
\end{remark}

\section{Global convergence of the Picard iteration}\label{sec:iterations}

We now study the ordinary fixed-point iteration for~\eqref{eq:FL},
which we call the Picard iteration:
\begin{equation}\label{eq:Picard}
	X_{k+1}=\FL(X_k)=\sum_iw_i(A_iX_k)^{1/2},\qquad k\ge0,
\end{equation}
with $X_0\in\T_n$. Each diagonal entry evolves independently of the other entries. On any
later superdiagonal, each entry satisfies a scalar affine recurrence whose coefficients
are determined by the diagonal and earlier superdiagonals. In general this iteration
approaches the mean only in the limit.

\begin{lemma} \label{lem:scalarrec}
	Suppose $z_{k+1}=\alpha_kz_k+\beta_k$, where $\alpha_k\to\alpha$, $|\alpha|<1$, and $\beta_k\to\beta$. Then $z_k\to\beta/(1-\alpha)$.
\end{lemma}
\begin{proof}
	Set $z_* =\beta/(1-\alpha)$. Then
	\[
	z_{k+1}-z_* =\alpha_k(z_k-z_*)+\varepsilon_k,
	\qquad \varepsilon_k=(\alpha_k-\alpha)z_*+\beta_k-\beta\longrightarrow0.
	\]
	For sufficiently large $k$, $|\alpha_k|\le q<1$. Iterating the resulting inequality gives a geometrically decreasing initial term and a convolution of powers of $q$ with a sequence tending to zero. Split that convolution into a finite initial part and a uniformly small tail to obtain convergence.
\end{proof}

\begin{theorem}[Global convergence]\label{thm:global}
	For every $\w\in\Delta_m$, $A_1,\ldots,A_m\in\T_n$, and $X_0\in\T_n$, the Picard iteration \eqref{eq:Picard}
	converges to $X_* =\W(\w;\A)$. Its diagonal is given exactly by
	\begin{equation}\label{eq:diagonaliteration}
		(X_k)_{pp}=d_p\exp\left(2^{-k}\log\frac{(X_0)_{pp}}{d_p}\right).
	\end{equation}
\end{theorem}
\begin{proof}
	The map $\FL$ preserves $\T_n$. The diagonal equation is
	\[
	(X_{k+1})_{pp}=s_p\sqrt{(X_k)_{pp}}.
	\]
	Dividing by $d_p=s_p^2$ and taking logarithms proves~\eqref{eq:diagonaliteration}. Thus the diagonal converges to $D_*=\diag(d_1,\ldots,d_n)$ and remains bounded above and away from zero.
	
	For an arbitrary current matrix $X$, put $r_p=\sqrt{x_{pp}}$. The square-root recurrence shows that
	\begin{equation}\label{eq:affineiterate}
		\FL(X)_{pq}=\alpha_{pq}(X)x_{pq}+f_{pq}(X_{<q-p}),
	\end{equation}
	where
	\begin{equation}\label{eq:alphal}
		\alpha_{pq}(X)=\sum_iw_i
		\frac{a_{i,p}}{r_p\sqrt{a_{i,p}}+r_q\sqrt{a_{i,q}}}.
	\end{equation}
	Here the remainder is continuous in the positive diagonal and the earlier superdiagonals. The diagonal convergence implies $\alpha_{pq}(X_k)\to\lambda_{pq}\in(0,1)$.
	
	Assume inductively that all superdiagonals preceding $q-p$ converge to those of $X_*$. The affine remainder in~\eqref{eq:affineiterate} then converges to its value at $X_*$. Lemma~\ref{lem:scalarrec} proves convergence of the $(p,q)$ entry. Its limit equals $(X_*)_{pq}$ because the limiting affine equation has coefficient $1-\lambda_{pq}>0$ and is satisfied by the mean. Induction over all superdiagonals completes the proof.
\end{proof}

The limiting coefficients of these recurrences are also the diagonal entries of the
derivative at the mean.

\begin{theorem} \label{thm:rates}
	In coordinates ordered by increasing superdiagonal, $D\FL(X_*)$ is triangular and
	\begin{equation}\label{eq:spectrumiteration}
		\spec D\FL(X_*)=\{1/2\}\cup\{\lambda_{pq}:p<q\}.
	\end{equation}
	The value $1/2$ occurs once for each diagonal coordinate, and $\lambda_{pq}$ occurs for the $(p,q)$ coordinate, with these multiplicities combined when values coincide. Put
	\[
	\rho_L = \max \left\{ \frac{1}{2}, \max_{p<q} \lambda_{pq} \right\} < 1,
	\]
	where the second maximum is omitted for $n=1$. For every $\rho_L<r<1$ and every $X_0\in\T_n$,
	\begin{equation}\label{eq:asymptoticrate}
		\|X_k-X_*\|=O(r^k).
	\end{equation}
\end{theorem}
\begin{proof}
	Each output entry depends only on its own coordinate and earlier superdiagonals. Its derivative with respect to its own coordinate is $\lambda_{pq}$ at $X_*$. On a diagonal coordinate the derivative is $s_p/(2\sqrt{d_p})=1/2$. This proves the triangular form and its spectrum.
	
	Choose $q$ with $\rho_L<q<r$. There is an equivalent norm for which the operator norm of $D\FL(X_*)$ is less than $q$. By continuity of the derivative, $\FL$ is Lipschitz with constant at most $r$ on a sufficiently small convex neighborhood of $X_*$. Global convergence implies that the iterates eventually enter this neighborhood. The local geometric estimate and equivalence of norms yield~\eqref{eq:asymptoticrate}.
\end{proof}

The estimate describes the tail of an orbit. In a fixed norm a nonnormal derivative can
allow early errors to grow. If $\diag X_0=D_*$ and $n\ge2$, every diagonal error is zero;
restricting the derivative to that fiber replaces $\rho_L$ by $\max_{p<q}\lambda_{pq}$.

Example~\ref{proj:slow-example} below realizes the Picard and projection factors on the same two-dimensional family; both can be arbitrarily close to one.

For inputs with constant positive diagonals, the convergence factor is as follows.

\begin{corollary} \label{cor:CPrate}
	If $A_i=c_iU_i\in\CP_n$, then $\rho_L=1/2$. For every $1/2<r<1$, the iteration~\eqref{eq:Picard} satisfies $\|X_k-X_*\|=O(r^k)$.
\end{corollary}
\begin{proof}
	Here $s_p=s=\sum_iw_i\sqrt{c_i}$ and $b_{i,p}=s\sqrt{c_i}$ for every $p$. Consequently,
	\[
	\lambda_{pq}=\sum_iw_i\frac{c_i}{2s\sqrt{c_i}}=\frac12.
	\]
	Apply Theorem~\ref{thm:rates} to complete the proof.
\end{proof}

\section{Global convergence of the projection iteration}\label{proj:section}

On the positive definite cone, the projection mean algorithm of
\'Alvarez-Esteban, del Barrio, Cuesta-Albertos, and Matr\'an~\cite{AE}
uses the fixed-point update
\begin{equation}\label{proj:definition}
	K(Z)=Z^{-1/2}
	\left[\sum_{i=1}^m w_i
	(Z^{1/2}A_iZ^{1/2})^{1/2}\right]^2Z^{-1/2}.
\end{equation}
The same formula defines an analytic map on $\T_n$.
We call~\eqref{proj:definition} the projection update on $\T_n$ by analogy with the
positive definite case; the formula itself is algebraic. Its diagonal no longer evolves by
iteration: one update sets it to the diagonal of the mean.
Throughout this section, fix $\w\in\Delta_m$ and
$\A=(A_1,\ldots,A_m)\in\T_n^m$, write $X_*=\W(\w;\A)$, and recall the
diagonal notation~\eqref{eq:diagonalnotation}, the prescribed diagonal
$D_*=\diag X_*$, and the fiber $\mathcal E_{D_*}$ from~\eqref{eq:fiber}.
Terms with zero weight can be omitted.

\subsection{One-step diagonal normalization}

A useful implementation of $K$ follows from expressing it in terms of $\FL$.

\begin{proposition}
	\label{proj:normalization}
	For every $Z\in\T_n$, set $T(Z)=\sum_iw_i(A_i\#Z^{-1})$. Then
	\begin{equation}\label{proj:alternative}
		K(Z) = \FL(Z)^2 Z^{-1} = Z^{-1/2} \FS(Z)^{2} Z^{-1/2}
		= Z^{-1} \FR(Z)^2
		= T(Z) Z T(Z).
	\end{equation}
	The unique fixed point of $K$ in $\T_n$ is $X_*$, and
	\begin{equation}\label{proj:diag}
		\diag K(Z)=D_*.
	\end{equation}
	Consequently, for every $S_0\in\T_n$, the iterates
	\begin{equation}\label{proj:iteration}
		S_{k+1}=K(S_k)
	\end{equation}
	satisfy, for $k\ge1$,
	\begin{equation}\label{proj:invariants}
\diag S_k=D_*=\diag X_*.
	\end{equation}
\end{proposition}

\begin{proof}
	Similarity covariance of the principal square root gives
	\[
	\FS(Z)=Z^{1/2}\FL(Z)Z^{-1/2},
	\qquad
	\FR(Z)=Z\FL(Z)Z^{-1}.
	\]
	Substitution into \eqref{proj:definition} proves the first three
	expressions in \eqref{proj:alternative}.
	The identity
	$T(Z)=\FL(Z)Z^{-1}=Z^{-1}\FR(Z)$ proves the fourth.
	All these matrices are upper triangular with positive diagonal.
	Analyticity follows from that of products, inverses, and principal
	square roots on $\T_n$.
	
	If $K(Z)=Z$, then $\FL(Z)^2=Z^2$.
	Both $\FL(Z)$ and $Z$ are square roots of $Z^2$ in $\T_n$,
	so uniqueness of the positive-diagonal triangular square root gives
	$\FL(Z)=Z$. Conversely, this last equation implies $K(Z)=Z$.
	Unique solvability of the Wasserstein equation identifies the fixed
	point as $X_*$.
	
For $z_p=z_{pp}$, the $(p,p)$ entry of $K(Z)=\FL(Z)^2Z^{-1}$ is
$(s_p\sqrt{z_p})^2/z_p=d_p$, independently of $Z$.
\end{proof}

For positive definite inputs, the traces of the projection iterates increase monotonically
to the trace of the barycenter~\cite{AE}. On $\T_n$ the trace already has its limiting
value after one update:
\[
\tr S_k=\tr S_{k+1}=\tr X_*\qquad(k\ge1).
\]
Thus the trace increments provide no stopping criterion or
convergence-rate information for this triangular iteration.

\subsection{Global convergence and convergence factors}

By Proposition~\ref{proj:normalization}, the fiber $\mathcal E_{D_*}$
is invariant under $K$ and contains all iterates after the first update.
On this fiber, retain the coefficients
$\lambda_{pq}$ and $\theta_{pq}=1-\lambda_{pq}$ from \eqref{eq:lambdatheta}, and
introduce normalized diagonal profiles and projection coefficients by
\begin{equation}\label{proj:profiles}
	h_{i,p}=\frac{\sqrt{a_{i,p}}}{s_p},\qquad
	\kappa_{pq}=1-\frac{d_p+d_q}{d_q}\theta_{pq}.
\end{equation}
For every $p$, $\sum_iw_ih_{i,p}=1$.

On this fiber $\kappa_{pq}$ takes the place of the Picard coefficient $\lambda_{pq}$. Its
expression as a sum of squares identifies precisely when the dependence on $z_{pq}$
disappears.

\begin{lemma} \label{proj:affine}
	For $Z\in\mathcal E_{D_*}$ and $p<q$,
	\begin{equation}\label{proj:band}
		K(Z)_{pq}=\kappa_{pq}z_{pq}
		+\gamma_{pq}(Z_{<q-p}),
	\end{equation}
	where $Z_{<r}$ denotes the diagonal and the first $r-1$
	superdiagonals, and $\gamma_{pq}$ is a polynomial in those earlier
	off-diagonal entries. Moreover,
	\begin{align}
		\kappa_{pq}
		&=1-(d_p+d_q)\sum_iw_i
		\frac{h_{i,p}h_{i,q}}{d_ph_{i,p}+d_qh_{i,q}}
		\label{proj:kappa-harmonic}\\
		&=\frac{d_pd_q}{d_p+d_q}
		\sum_iw_i
		\frac{(h_{i,p}-h_{i,q})^2}
		{d_ph_{i,p}+d_qh_{i,q}}.\label{proj:kappa-variance}
	\end{align}
	In particular,
	\begin{equation}\label{proj:kappa-range}
		0\le\kappa_{pq}<1,\qquad
		\kappa_{pq}<\lambda_{pq}.
	\end{equation}
	The equality $\kappa_{pq}=0$ holds exactly when
	$h_{i,p}=h_{i,q}$ for every $i$ with $w_i>0$.
\end{lemma}

\begin{proof}
	Put $F=\FL(Z)$. The square-root recurrence on the fixed diagonal
	fiber gives
	\[
	F_{pp}=d_p,\qquad
	F_{pq}=\lambda_{pq}z_{pq}+f_{pq}(Z_{<q-p}),
	\]
	with polynomial $f_{pq}$.
	In $Z^{-1}$, the coefficient of $z_{pq}$ is
	$-1/(d_pd_q)$; all other terms depend only on earlier bands.
	Using $K(Z)=F^2Z^{-1}$, the coefficient of $z_{pq}$ is therefore
	\[
	\frac{d_p+d_q}{d_q}\lambda_{pq}-\frac{d_p}{d_q}
	=1-\frac{d_p+d_q}{d_q}\theta_{pq}
	=\kappa_{pq}.
	\]
	All remaining terms are polynomials in earlier entries, proving
	\eqref{proj:band}.
	
	Since $a_{i,p}=d_ph_{i,p}^2$ and $b_{i,p}=d_ph_{i,p}$,
	the identity $\sum_iw_ih_{i,p}=1$ gives
	\[
	\theta_{pq}
	=d_q\sum_iw_i
	\frac{h_{i,p}h_{i,q}}{d_ph_{i,p}+d_qh_{i,q}}.
	\]
	This proves \eqref{proj:kappa-harmonic}.
	To obtain \eqref{proj:kappa-variance}, expand its squared numerator
	and use both identities
	$\sum_iw_ih_{i,p}=\sum_iw_ih_{i,q}=1$.
	The variance expression proves nonnegativity and characterizes
	equality. The sum in \eqref{proj:kappa-harmonic} is strictly positive,
	so $\kappa_{pq}<1$. Finally,
	\[
	\kappa_{pq}
	=\lambda_{pq}-\frac{d_p}{d_q}\theta_{pq}
	<\lambda_{pq},
	\]
	because $\theta_{pq}>0$.
\end{proof}

The scalar recurrence~\eqref{proj:band} gives both global convergence and a rate for each
superdiagonal.

\begin{theorem}
	\label{proj:global}
	For every $\w\in\Delta_m$, $\A\in\T_n^m$, and $S_0\in\T_n$,
	the sequence \eqref{proj:iteration} converges to $X_*=\W(\w;\A)$.
	Set
	\begin{equation}\label{proj:rho}
		\rho_P=\max_{p<q}\kappa_{pq},
	\end{equation}
	with $\rho_P=0$ when $n=1$. If $\rho_P>0$, then, in any fixed
	matrix norm,
	\begin{equation}\label{proj:polynomial-rate}
		\|S_k-X_*\|=O\bigl(k^{n-2}\rho_P^k\bigr).
	\end{equation}
	In all cases, for every $\rho_P<q<1$,
	\begin{equation}\label{proj:geometric-rate}
		\|S_k-X_*\|=O(q^k),\qquad
		\limsup_{k\to\infty}\|S_k-X_*\|^{1/k}\le\rho_P.
	\end{equation}
	When $\rho_P=0$, the iteration terminates finitely, as specified
	in Proposition~\ref{proj:finite}.
\end{theorem}

\begin{proof}
After one update all iterates lie in $\mathcal E_{D_*}$. Subtract~\eqref{proj:band} at
$X_*$ from the same equation at $S_k$. On the first superdiagonal the error is multiplied
by $\kappa_{pq}<1$ at each step. On any later superdiagonal the additional term is the
difference between two values of $\gamma_{pq}$. It tends to zero if the earlier entries
converge to those of $X_*$. Lemma~\ref{lem:scalarrec} and induction on $q-p$ now prove
convergence.
	
	Assume $\rho_P>0$. On the first superdiagonal the error is
	$O(\rho_P^k)$. On any later band, convergence of the earlier entries
	places them in a bounded set. The polynomial forcing terms are
	Lipschitz on the convex hull of this set and their limiting values.
	If all earlier band errors are
	$O(k^{r-2}\rho_P^k)$, subtracting the fixed-point equation gives
	\[
	|e_{pq,k+1}|
	\le\rho_P|e_{pq,k}|+Ck^{r-2}\rho_P^k,
	\qquad q-p=r.
	\]
	Summing this recurrence yields
	$e_{pq,k}=O(k^{r-1}\rho_P^k)$.
	Induction up to $r=n-1$ proves \eqref{proj:polynomial-rate}.
	It implies \eqref{proj:geometric-rate} when $\rho_P>0$.
	For $\rho_P=0$, \eqref{proj:band} corrects one additional
	superdiagonal at each sweep after the diagonal is fixed,
	so finite termination follows; the sharper count is proved below.
\end{proof}

Differentiating the same recurrence identifies the spectrum of the full derivative: the
diagonal coordinates contribute zeros because $\diag K(Z)$ is constant.

\begin{corollary}
	\label{proj:spectrum}
	In coordinates ordered by increasing superdiagonal, $DK(X_*)$ is
	triangular and
	\begin{equation}\label{proj:Jacobian-spectrum}
		\spec DK(X_*)=\{0\}\cup\{\kappa_{pq}:p<q\}.
	\end{equation}
	The zero on the diagonal occurs once for each diagonal coordinate.
	For $n\ge2$,
	\begin{equation}\label{proj:comparison}
		\rho_P<\max_{p<q}\lambda_{pq}
		\le\rho_L,\qquad
		\rho_L=\max\left\{\frac12,\max_{p<q}\lambda_{pq}\right\}.
	\end{equation}
	For $n=1$, $\rho_P=0<\rho_L=1/2$.
	If $0<\alpha\le a_{i,p}\le\beta$ for all active inputs and all $p$,
	then
	\begin{equation}\label{proj:condition-bound}
		\rho_P\le1-\sqrt{\alpha/\beta}.
	\end{equation}
\end{corollary}

\begin{proof}
	Every output coordinate depends only on its own coordinate and
	earlier bands. The output diagonal is constant, and the
	off-diagonal coefficients at $X_*$ are $\kappa_{pq}$.
	This proves \eqref{proj:Jacobian-spectrum}.
	The comparison follows from
	$\kappa_{pq}<\lambda_{pq}$ for every pair.
	For \eqref{proj:condition-bound}, the assumed diagonal bounds give
	$h_{i,p}\ge\sqrt{\alpha/\beta}=:\eta$.
	Consequently,
	\[
	\frac{h_{i,p}h_{i,q}}{d_ph_{i,p}+d_qh_{i,q}}
	=\frac1{d_p/h_{i,q}+d_q/h_{i,p}}
	\ge\frac{\eta}{d_p+d_q}.
	\]
	Use \eqref{proj:kappa-harmonic} and $\sum_iw_i=1$.
\end{proof}

The comparison \eqref{proj:comparison} concerns worst asymptotic
spectral factors. It does not assert a pointwise comparison of
errors in a prescribed norm or of total computational cost.
The polynomial prefactor in \eqref{proj:polynomial-rate} accounts
for propagation through successive superdiagonals and possible
nonnormality of the derivative.

On the first superdiagonal there is an exact error formula:
\begin{equation}\label{proj:first-band-error}
	(S_{k+1}-X_*)_{p,p+1}
	=\kappa_{p,p+1}(S_k-X_*)_{p,p+1},\qquad k\ge1.
\end{equation}
Thus these entries approach their limiting values without
overshooting after the first update. Later bands have
nonconstant forcing, so their individual errors need not be monotone.

The two iterations use different updates. To compare them with a common stopping test,
write both residuals in terms of $\mathcal R(Z)=Z-\FL(Z)$ and recall that $\LL=D\mathcal
R(X_*)$.

\begin{proposition}[Projection residual and linearization]
\label{proj:residual}
	For $Z\in\T_n$, put $\mathcal R(Z)=Z-\FL(Z)$ and
	$\mathcal R_K(Z)=Z-K(Z)$. Then
	\begin{equation}\label{proj:exact-residual}
		\mathcal R_K(Z)=\mathcal R(Z)+\FL(Z)\mathcal R(Z)Z^{-1}
		=\mathcal R(Z)+Z\mathcal R(Z)Z^{-1}-\mathcal R(Z)^2Z^{-1}.
	\end{equation}
	At $X_*$, define $\mathcal M_{X_*}(G)=G+X_*GX_*^{-1}$ and
	$\mathcal S_{X_*}(V)=X_*V+VX_*$ on $\ut_n$. Then
	\begin{equation}\label{proj:residual-derivative}
		D\mathcal R_K(X_*)=\operatorname{Id}-DK(X_*)=\mathcal M_{X_*}\LL,
		\qquad
		\mathcal M_{X_*}^{-1}(G)=\mathcal S_{X_*}^{-1}(GX_*).
	\end{equation}
	In particular, $D\mathcal R_K(X_*)$ is invertible, with eigenvalues
	$1$ and $1-\kappa_{pq}$, $p<q$, and there are a neighborhood of $X_*$
	and a constant $C>0$ such that
	\begin{equation}\label{proj:residual-error}
		\|Z-X_*\|\le C\|Z-K(Z)\|
	\end{equation}
	throughout that neighborhood.
\end{proposition}

\begin{proof}
	Substituting $\FL(Z)=Z-\mathcal R(Z)$ into $K(Z)=\FL(Z)^2Z^{-1}$ gives
	\[
	K(Z)=(Z-\mathcal R(Z))^2Z^{-1}
	=Z-\mathcal R(Z)-Z\mathcal R(Z)Z^{-1}+\mathcal R(Z)^2Z^{-1},
	\]
	which is the second expression in~\eqref{proj:exact-residual}; the
	first follows from $Z\mathcal R(Z)-\mathcal R(Z)^2=\FL(Z)\mathcal R(Z)$.
	Differentiating the first expression at $X_*$, where
	$\mathcal R(X_*)=0$ and $\FL(X_*)=X_*$, gives
	$D\mathcal R_K(X_*)[H]=\LL(H)+X_*\LL(H)X_*^{-1}$, which is the
	factorization in~\eqref{proj:residual-derivative}. Since
	$\mathcal M_{X_*}(G)X_*=\mathcal S_{X_*}(G)$ and the triangular
	Sylvester operator $\mathcal S_{X_*}$ is invertible because $X_*$ has
	positive diagonal, $\mathcal M_{X_*}$ is invertible with the stated
	inverse. By \eqref{proj:Jacobian-spectrum}, the eigenvalues of
	$\operatorname{Id}-DK(X_*)$ are $1$ and $1-\kappa_{pq}$, all strictly
	positive. The inverse function theorem applied to $\mathcal R_K$
	gives~\eqref{proj:residual-error}.
\end{proof}

\subsection{Finite termination and structural properties}

\begin{proposition}[Proportional diagonal profiles]\label{proj:finite}
	The condition $\rho_P=0$ is equivalent to the existence of a
	positive diagonal matrix $D_0$ and scalars $c_i>0$ such that
	\begin{equation}\label{proj:common-profile}
		\diag A_i=c_iD_0\qquad(w_i>0).
	\end{equation}
	Under this condition, for every $S_0\in\T_n$,
	\begin{equation}\label{proj:finite-count}
		S_{\max\{1,n-1\}}=X_*.
	\end{equation}
	If $\diag S_0 = D_*$, then $S_{n-1}=X_*$; for $n=1$ this means
	$S_0 = X_* = D_*$.
	In particular, \eqref{proj:finite-count} holds for all input tuples
	in $\CP_n$, including tuples in $\U_n$.
\end{proposition}

\begin{proof}
	For $n\ge2$, the equality criterion in
	Lemma~\ref{proj:affine} shows that $\rho_P=0$ exactly when
	$h_{i,p}=h_i$ is independent of $p$ for each active $i$.
	Then $a_{i,p}=h_i^2d_p$, which gives
	\eqref{proj:common-profile}.
	Conversely, write $D_0=\diag(\delta_1,\ldots,\delta_n)$ and
	$\gamma=\sum_iw_i\sqrt{c_i}$.
	Then $s_p=\gamma\sqrt{\delta_p}$ and
	$h_{i,p}=\sqrt{c_i}/\gamma$, independently of $p$.
	For $n=1$ both conditions always hold.
	
	On $\mathcal E_{D_*}$, all coefficients $\kappa_{pq}$ vanish.
	Thus the first superdiagonal is correct after one sweep, the second
	after two, and so on. This proves the assertion for an initial
	matrix on the prescribed diagonal.
	
	To obtain the sharper count for arbitrary initial diagonals,
	we show that the first update already corrects the first band.
	Let $Z\in\T_n$, $z_p=z_{pp}$, and $q=p+1$. Set
	\[
	u_p=\sqrt{\delta_pz_p},\qquad
	G_{pq}=\sum_iw_i\frac{(A_i)_{pq}}{\sqrt{c_i}},
	\qquad F=\FL(Z).
	\]
	The first-superdiagonal square-root formula gives
	\[
	F_{pp}=\gamma u_p,\qquad
	F_{pq}=
	\frac{\gamma\delta_pz_{pq}+z_qG_{pq}}{u_p+u_q}.
	\]
	Since $K(Z)=F^2Z^{-1}$,
	\[
	K(Z)_{pq}
	=\frac{F_{pp}+F_{qq}}{z_q}F_{pq}
	-\frac{F_{pp}^2}{z_pz_q}z_{pq}
	=\gamma G_{pq}.
	\]
	This value is independent of $Z$ and therefore equals
	$(X_*)_{pq}$. The first update fixes both the diagonal and first
	superdiagonal. Each later update fixes the next band, proving
	\eqref{proj:finite-count}. The case $n=1$ follows directly from
	\eqref{proj:diag}.
\end{proof}

\begin{proposition}\label{proj:properties}
The projection update respects simultaneous permutation of inputs and weights, omission of zero weights, triangular similarity, restriction to consecutive principal blocks, and tensor products with product weights as in~\eqref{eq:tensor-product}. Moreover, for $c>0$,
\begin{equation}\label{proj:scaling}
 K_{\w,\A}(cZ)=K_{\w,\A}(Z),\qquad K_{\w,c\A}(Z)=cK_{\w,\A}(Z).
\end{equation}
If $Z,A_1,\ldots,A_m$ commute pairwise, then $K(Z)=(\sum_iw_i A_i^{1/2})^2=X_*$.
\end{proposition}
\begin{proof}
Use $K(Z)=\FL(Z)^2Z^{-1}$. Permutation and zero-weight omission follow from the sum; products, inverses and principal roots respect the stated similarities and block restrictions. On product tuples the two sums of roots factor as in the proof of~\eqref{eq:tensor-product}. Scaling either $Z$ or every $A_i$ multiplies $\FL(Z)$ by $\sqrt c$, giving~\eqref{proj:scaling}. If $Z,A_1,\ldots,A_m$ commute pairwise, $\FL(Z)=(\sum_iw_iA_i^{1/2})Z^{1/2}$, which proves the last identity.
\end{proof}

\begin{example}\label{proj:slow-example}
For $0<a<1$, let $A_1=\diag((1+a)^2,(1-a)^2)$ and $A_2=\diag((1-a)^2,(1+a)^2)$ have equal weights. Then $D_*=X_*=I_2$. Start both methods at $I_2+zE_{12}$ with $z\ne0$. The first band is scalar and its forcing term vanishes at the diagonal fixed point. Substituting the diagonals in~\eqref{eq:lambdatheta} and~\eqref{proj:kappa-variance} gives, for $k\ge0$,
\[
 X_k=I_2+\left(\frac{1+a^2}{2}\right)^kzE_{12},
 \qquad S_k=I_2+a^{2k}zE_{12}.
\]
Thus the two error ratios are exactly $(1+a^2)/2$ and $a^2$, respectively. Both tend to one as $a\uparrow1$. Although the inputs commute, the starting matrix does not, so the one-step assertion of Proposition~\ref{proj:properties} does not apply.
\end{example}

\subsection{Implementation and cost of the iterations}\label{sec:implementation}
An implementation of the projection update should evaluate
$F=\FL(Z)$ by the square-root recurrence and then solve the triangular
matrix equation $K(Z)Z=F^2$ by a right triangular solve, instead of
forming $Z^{-1}$. With classical dense kernels, each Picard or
projection update then costs $O(mn^3)$ arithmetic operations, and $k$
updates together with the residual evaluations used for stopping cost
$O((k+1)mn^3)$. The root matrices can be accumulated one at a time,
using $O(n^2)$ working storage beyond the stored inputs, whereas the
cached finite recursion of Section~\ref{sec:algorithms} retains
$O(mn^2)$ root storage. Update counts of different methods are
therefore not comparable units of work; Section~\ref{sec:comparison}
reports both update counts and times. For stopping decisions, a matrix
residual such as $\|\FL(S_k)-S_k\|$ or $\|K(S_k)-S_k\|$ is appropriate;
Proposition~\ref{proj:residual} and
Corollary~\ref{prop:residualrelation} below relate both residuals to
the error.

\section{Conditioning, error estimation, and backward error}
\label{sec:numericalanalysis}

How much does the mean change when the input matrices or their weights vary?
This is a question about conditioning. For fixed problem data, we ask how the residual
of an approximate mean bounds its distance from the exact mean. For backward error,
we keep the weights fixed and construct perturbations of the input matrices for which
the approximation is the exact mean. Throughout this section, matrices carry the Frobenius norm
and linear maps on $\ut_n$ its induced norm; $\|\cdot\|_2$ denotes the matrix spectral
norm.

\subsection{Structured application of the sensitivity operator}
Let $X_*=\W(\w;\A)$ and retain the roots $R_i=(A_iX_*)^{1/2}$ from
Algorithm~\ref{alg:entry}. Proposition~\ref{prop:derivative} expresses a first variation
as the solution of $\LL(H)=G$. We can solve this equation using the stored roots, without
assembling the $n(n+1)/2$ by $n(n+1)/2$ matrix of $\LL$.

\begin{proposition}[Cubic-cost linearized solve]\label{prop:linsolve}
Given $G\in\ut_n$ and the root arrays $R_i$, the equation
$\LL(H)=G$ can be solved in $O(mn^3)$ arithmetic operations and
$O(mn^2)$ storage. Specifically, define $V_i$ by
$R_iV_i+V_iR_i=A_iH$. On the diagonal set
\[
 h_{pp}=2g_{pp},\qquad
 (V_i)_{pp}=\frac{a_{i,p}h_{pp}}{2b_{i,p}}.
\]
For $p<q$, in increasing superdiagonal order, put
\begin{align*}
 c_{i,pq}={}&\sum_{\ell=p+1}^{q}(A_i)_{p\ell}h_{\ell q}
 -\sum_{\ell=p+1}^{q}(R_i)_{p\ell}(V_i)_{\ell q}
 -\sum_{\ell=p}^{q-1}(V_i)_{p\ell}(R_i)_{\ell q},\\
 h_{pq}={}&\frac{g_{pq}+\sum_iw_i
                     c_{i,pq}/(b_{i,p}+b_{i,q})}{\theta_{pq}},
 \qquad
 (V_i)_{pq}=\frac{a_{i,p}h_{pq}+c_{i,pq}}{b_{i,p}+b_{i,q}}.
\end{align*}
\end{proposition}
\begin{proof}
In the Sylvester equation the only terms involving the current
unknowns are $(b_{i,p}+b_{i,q})(V_i)_{pq}$ and $a_{i,p}h_{pq}$.
All entries in $c_{i,pq}$ belong to earlier superdiagonals.
Substitute the Sylvester equation into $H=G+\sum_iw_iV_i$.
This gives the displayed equations, including $h_{pp}=2g_{pp}$.
The same sum count as in Proposition~\ref{prop:cost} proves the
work and storage bounds.
\end{proof}

With the weights fixed, the normwise relative condition number for perturbations of the input matrices is
\begin{equation}\label{eq:conditionnumber}
 \operatorname{cond}_{\mathrm{rel}}(\w;\A)
 =\frac1{\|X_*\|_{\mathrm F}}
 \sup_{\|E_i\|_{\mathrm F}\le\|A_i\|_{\mathrm F}}
 \left\|\LL^{-1}\sum_iw_i\mathcal S_i^{-1}(E_iX_*)
 \right\|_{\mathrm F}.
\end{equation}
Analytic dependence and Proposition~\ref{prop:derivative} show that
perturbations $\|\Delta A_i\|_{\mathrm F}\le
\varepsilon\|A_i\|_{\mathrm F}$ give relative output error at most
$\operatorname{cond}_{\mathrm{rel}}\varepsilon+O(\varepsilon^2)$
as $\varepsilon\to0$. The supremum is over upper triangular
directions. Small perturbations preserve positivity of the
diagonals. Formula~\eqref{eq:conditionnumber} specifies the
conditioning of the problem, rather than the accuracy of a
particular algorithm. The derivative and its inverse admit
structured applications; computing a tight induced norm may
require additional work.

\subsection{A quantitative inverse bound}
The divisors $\theta_{pq}$ control one entry at a time. To bound the error in a matrix
norm, we must also account for errors passed from one superdiagonal to the next.

All operator norms in this subsection are induced by the Frobenius
norm on $\ut_n$. Define the coordinatewise operator $\mathcal D_0$ by
\[
 (\mathcal D_0H)_{pp}=\tfrac12h_{pp},\qquad
 (\mathcal D_0H)_{pq}=\theta_{pq}h_{pq}\quad(p<q),
\]
and put $\mathcal N_0=\LL-\mathcal D_0$ and
$\delta=\min(\{1/2\}\cup\{\theta_{pq}:p<q\})$.

\begin{proposition}
\label{prop:quantitative}
With the notation of Proposition~\ref{prop:derivative},
\begin{equation}\label{eq:finiteinverse}
 \LL^{-1}=\sum_{j=0}^{n-1}
       (-\mathcal D_0^{-1}\mathcal N_0)^j\mathcal D_0^{-1},
 \qquad
 \|\LL^{-1}\|\le\Gamma_L:=
 \frac1\delta\sum_{j=0}^{n-1}
       \|\mathcal D_0^{-1}\mathcal N_0\|^j.
\end{equation}
In particular, the first variation $H$ in~\eqref{eq:sensitivity}
satisfies
\begin{equation}\label{eq:quantperturb}
 \|H\|_{\mathrm F}\le\Gamma_L\left(
 \|X\|_2\sum_iw_i\|\mathcal S_i^{-1}\|
                 \|E_i\|_{\mathrm F}
       +\sum_i|\eta_i|\|R_i\|_{\mathrm F}\right).
\end{equation}
Let $\mathcal R(Y)=Y-\FL(Y)$. On any convex neighborhood $\mathcal V$
of $X$ in $\T_n$ for which
$\|D\mathcal R(Y)-\LL\|\le(2\Gamma_L)^{-1}$, one has
\begin{equation}\label{eq:localquantresidual}
 \|Y-X\|_{\mathrm F}\le2\Gamma_L\|\mathcal R(Y)\|_{\mathrm F}
 \qquad(Y\in\mathcal V).
\end{equation}
\end{proposition}
\begin{proof}
The operator $\mathcal N_0$ sends a coordinate on a given
superdiagonal only to strictly later superdiagonals. Multiplication
by $\mathcal D_0^{-1}$ preserves each superdiagonal. Consequently,
$(\mathcal D_0^{-1}\mathcal N_0)^n=0$; the finite geometric-series
identity proves~\eqref{eq:finiteinverse}. Also
$\|\mathcal D_0^{-1}\|=\delta^{-1}$.
Apply this bound to~\eqref{eq:sensitivity}, using
$\|E_iX\|_{\mathrm F}\le\|E_i\|_{\mathrm F}\|X\|_2$, to obtain
\eqref{eq:quantperturb}.

For $H=Y-X$, integration along the segment from $X$ to $Y$ gives
\[
 \mathcal R(Y)=\LL H+E,\qquad
 \|E\|_{\mathrm F}\le(2\Gamma_L)^{-1}\|H\|_{\mathrm F}.
\]
Multiply by $\LL^{-1}$ and absorb the resulting term
$\|H\|_{\mathrm F}/2$ to prove~\eqref{eq:localquantresidual}.
The required neighborhoods exist by continuity of $D\mathcal R$.
\end{proof}

In~\eqref{eq:finiteinverse}, $\delta^{-1}$ measures the effect of the divisors; higher
powers of $\mathcal D_0^{-1}\mathcal N_0$ account for propagation between bands. Even if
all the divisors are fixed, the inverse norm can be arbitrarily large, as the next example
shows.

\begin{example}[Fixed spectrum and growing residual sensitivity]
\label{ex:residualconditioning}
For a single input $A=I_2+\tau E_{12}$, the mean is $X_*=A$.
Here $R=A$ and $\mathcal S(V)=AV+VA$. From
$\mathcal S\LL(H)=HA$ it follows that
\[
 \LL^{-1}(G)=G+AGA^{-1}.
\]
Taking $G=E_{22}$ gives
$\LL^{-1}(E_{22})=2E_{22}+\tau E_{12}$, and hence
\[
 \|\LL^{-1}\|\ge\sqrt{4+\tau^2}.
\]
Nevertheless, every eigenvalue of $\LL$ is $1/2$ and every
eigenvalue of $D\FL(X_*)$ is $1/2$, for every $\tau$ (Theorem~\ref{thm:rates}).
With a single input matrix, the mean is the identity function of $A$, so its
relative condition number is one. Thus sensitivity to an equation
residual, sensitivity to input perturbations, and the asymptotic
iteration spectrum are distinct quantities.
\end{example}

\subsection{Relation between the two residuals}
The identity~\eqref{proj:exact-residual} relates the projection residual
$\mathcal R_K(Y)=Y-K(Y)$ to the Picard residual $\mathcal R(Y)$, and
Proposition~\ref{proj:residual} shows that both residuals control the
error locally. The finite inverse bound of
Proposition~\ref{prop:quantitative} makes the constant explicit.

\begin{corollary}[Quantitative projection-residual bound]
\label{prop:residualrelation}
With $\Gamma_L$ as in~\eqref{eq:finiteinverse} and
$\mathcal S_{X_*}(V)=X_*V+VX_*$,
\begin{equation}\label{eq:residualrelation}
 \|(\operatorname{Id}-DK(X_*))^{-1}\|
 \le\Gamma_L\|\mathcal S_{X_*}^{-1}\|\|X_*\|_2 .
\end{equation}
On a sufficiently small neighborhood of $X_*$,
\begin{equation}\label{eq:quantKresidual}
 \|Y-X_*\|_{\mathrm F}
 \le2\Gamma_L\|\mathcal S_{X_*}^{-1}\|\|X_*\|_2
                         \|Y-K(Y)\|_{\mathrm F}.
\end{equation}
\end{corollary}
\begin{proof}
Equation~\eqref{proj:residual-derivative} gives
\[
  (\id-DK(X_*))^{-1}=\LL^{-1}\mathcal M_{X_*}^{-1},\qquad
  \|\mathcal M_{X_*}^{-1}\|\le\|\mathcal S_{X_*}^{-1}\|\,\|X_*\|_2 .
\]

Submultiplicativity and~\eqref{eq:finiteinverse}
give~\eqref{eq:residualrelation}. The segment integration and absorption
argument used for~\eqref{eq:localquantresidual}, applied to
$\mathcal R_K$ in place of $\mathcal R$, gives~\eqref{eq:quantKresidual}.
\end{proof}

\subsection{A residual certificate around a computed approximation}
Estimate~\eqref{eq:localquantresidual} involves the unknown solution. To test an
approximation $Y$, one can instead fix the derivative at $Y$ and bound its variation on a
ball about $Y$. For the conclusion to be rigorous in floating-point arithmetic, the bounds
on that ball must themselves be verified.

\begin{theorem}[A posteriori error bound]\label{thm:certificate}
Let $Y\in\T_n$, let $J_Y=D\mathcal R(Y)$ be invertible, and let
$0<r<\min_p y_{pp}$. On the closed Frobenius ball
$\mathcal B_r(Y)\subset\ut_n$, suppose
\begin{equation}\label{eq:certificatehyp}
 \sup_{Z\in\mathcal B_r(Y)}
 \|J_Y^{-1}(D\mathcal R(Z)-J_Y)\|\le q<1,
 \qquad
 \eta:=\|J_Y^{-1}\mathcal R(Y)\|_{\mathrm F}\le(1-q)r.
\end{equation}
Then $X_*\in\mathcal B_r(Y)$ and
\begin{equation}\label{eq:certifiedbound}
 \|Y-X_*\|_{\mathrm F}\le\frac{\eta}{1-q}.
\end{equation}
On the prescribed diagonal fiber $\mathcal E_{D_*}$, the operator
$J_Y$ is invertible for every $Y$.
\end{theorem}
\begin{proof}
The ball lies in $\T_n$ by the restriction on $r$. Define
$T(Z)=Z-J_Y^{-1}\mathcal R(Z)$. Its derivative has norm at most
$q$ throughout the ball. Therefore
\[
 \|T(Z)-Y\|_{\mathrm F}
 \le q\|Z-Y\|_{\mathrm F}+\eta\le r.
\]
The contraction theorem gives a fixed point in the ball. It solves
$\mathcal R(Z)=0$, so Theorem~\ref{thm:existence} identifies it
with $X_*$. The inequality
$\|Y-X_*\|_{\mathrm F}\le\eta+q\|Y-X_*\|_{\mathrm F}$
proves~\eqref{eq:certifiedbound}.
Finally, on $\mathcal E_{D_*}$ the diagonal entries of
$(A_iY)^{1/2}$ are $b_{i,p}$. The coordinate diagonal of $J_Y$
is consequently $1/2$ and $\theta_{pq}$, independently of the
off-diagonal entries of $Y$.
\end{proof}

Write
$\mathcal S_{i,Z}(V)=(A_iZ)^{1/2}V+V(A_iZ)^{1/2}$.

\begin{lemma}\label{lem:ballbound}
	Let $Y\in\T_n$, $0<r<\min_p y_{pp}$, $R_i(Z)=(A_iZ)^{1/2}$, and
	$\sigma_i=\|\mathcal S_{i,Y}^{-1}\|$. If $4\sigma_i^2\|A_i\|_2\,r<1$, then
	for every $Z\in\mathcal B_r(Y)$,
	\[
	\|R_i(Z)-R_i(Y)\|_{\mathrm F}\le 2\sigma_i\|A_i\|_2\,r,
	\qquad
	\|\mathcal S_{i,Z}^{-1}\|\le M_i:=\frac{\sigma_i}{1-4\sigma_i^2\|A_i\|_2\,r}.
	\]
\end{lemma}
\begin{proof}
	Put $\Delta=R_i(Z)-R_i(Y)$. Expanding $R_i(Z)^2=A_iZ$ gives
	$\mathcal S_{i,Y}(\Delta)=A_i(Z-Y)-\Delta^2$, hence
	$x:=\|\Delta\|_{\mathrm F}$ satisfies
	$x\le\sigma_i(\|A_i\|_2\,r+x^2)$. Since $4\sigma_i^2\|A_i\|_2r<1$, the
	quadratic $\sigma_ix^2-x+\sigma_i\|A_i\|_2r$ has two positive roots
	$x_-<x_+$, and the inequality forces $x\le x_-$ or $x\ge x_+$. The map
	$Z\mapsto\|\Delta\|_{\mathrm F}$ is continuous on the convex ball and
	vanishes at $Z=Y$, so $x\le x_-\le 2\sigma_i\|A_i\|_2r$ throughout the
	ball. Finally $\mathcal S_{i,Z}(V)=\mathcal S_{i,Y}(V)+\Delta V+V\Delta$,
	a perturbation of norm at most $2\|\Delta\|_{\mathrm F}$, and the Neumann
	series gives $\|\mathcal S_{i,Z}^{-1}\|\le\sigma_i/(1-2\sigma_ix)\le M_i$.
\end{proof}

Lemma~\ref{lem:ballbound} supplies bounds $M_i$ valid throughout the ball. For any such
bounds,
\begin{equation}\label{eq:derivativeLipschitz}
 L_{\mathcal R}=2\sum_iw_iM_i^3\|A_i\|_2^2,
 \qquad q=\|J_Y^{-1}\|L_{\mathcal R}r
\end{equation}
is an admissible choice in the first inequality
of~\eqref{eq:certificatehyp}. Indeed, differentiating
$R_i(Z)^2=A_iZ$ twice gives
\[
 \mathcal S_{i,Z}\bigl(D^2R_i(Z)[H,G]\bigr)
 =-DR_i(Z)[H]DR_i(Z)[G]-DR_i(Z)[G]DR_i(Z)[H].
\]
The first derivative is $\mathcal S_{i,Z}^{-1}(A_iH)$.
The Frobenius product inequality gives
$\|D^2R_i(Z)\|\le2M_i^3\|A_i\|_2^2$; integration along
segments proves~\eqref{eq:derivativeLipschitz}.

For a concrete certificate take $m=1$, $A_1=X_*=I_2$, $E=E_{12}$, $Y=I_2+\varepsilon E$,
and $\varepsilon=10^{-3}$. We test the ball of radius $r=2\varepsilon$. Since $E^2=0$,
$Y^{1/2}=I_2+\varepsilon E/2$ and $\mathcal R(Y)=\varepsilon E/2$. On $\ut_2$ the map
$P(H)=EH+HE$ has $P^2=0$ and $\|P\|\le2$. Hence
\[
 \mathcal S_{1,Y}^{-1}=\tfrac12\id-\tfrac{\varepsilon}{8}P,
 \qquad J_Y^{-1}=2\id-\tfrac{\varepsilon}{2}P .
\]
Since $P(E)=0$, the exact Newton correction has norm $\eta=\varepsilon$. Also $\sigma_1<0.501$, $\|J_Y^{-1}\|\le2.001$, and Lemma~\ref{lem:ballbound} gives $M_1<0.51$. Hence $2(2.001)(0.51)^3 r<0.002$ and we may take $q=0.002$ in~\eqref{eq:certificatehyp}. The inclusion condition $\eta\le(1-q)r$ holds, and Theorem~\ref{thm:certificate} bounds the error by $1/998$, compared with its exact value $1/1000$. These rational upper estimates apply to the entire ball. No floating-point norm estimate is used.

\subsection{An exact structured backward-error identity}
Suppose a solver returns both an approximate mean and approximate roots. If their weighted
sum misses the computed mean by $r_0$, adding $r_0$ to each root makes the sum exact.
Squaring these corrected roots then determines perturbations of the inputs.

\begin{theorem}[Backward-error representation]\label{thm:backward}
Let $\widehat X,\widehat R_i\in\T_n$, and define
\[
 r_0=\widehat X-\sum_iw_i\widehat R_i,\qquad
 E_i=\widehat R_i^{\,2}-A_i\widehat X.
\]
Assume $\widetilde R_i=\widehat R_i+r_0$ has positive diagonal
for every $i$. Define, by a right triangular solve,
\begin{equation}\label{eq:backwarddata}
 \Delta A_i=
 (E_i+\widehat R_i r_0+r_0\widehat R_i+r_0^2)\widehat X^{-1}.
\end{equation}
Then $A_i+\Delta A_i\in\T_n$ and
\[
 \widehat X=\W(\w;A_1+\Delta A_1,\ldots,A_m+\Delta A_m).
\]
Moreover,
\begin{equation}\label{eq:backwardbound}
 \|\Delta A_i\|_{\mathrm F}\le
 \bigl(\|E_i\|_{\mathrm F}
 +2\|\widehat R_i\|_2\|r_0\|_{\mathrm F}
 +\|r_0\|_{\mathrm F}^2\bigr)\|\widehat X^{-1}\|_2.
\end{equation}
\end{theorem}
\begin{proof}
Expansion of $(\widehat R_i+r_0)^2$ gives
$(A_i+\Delta A_i)\widehat X=\widetilde R_i^{2}$.
Hence $A_i+\Delta A_i=\widetilde R_i^{2}\widehat X^{-1}$ is triangular with positive diagonal.
 Thus $\widetilde R_i$
is the principal square root of this product. Since
$\sum_iw_i=1$, one has $\sum_iw_i\widetilde R_i=\widehat X$.
Uniqueness proves the assertion. Submultiplicativity and the
triangle inequality give~\eqref{eq:backwardbound}.
\end{proof}

The diagonal condition holds, for example, if
$\max_p|(r_0)_{pp}|<\min_{i,p}(\widehat R_i)_{pp}$.
The identities give a structured backward-error measure for an
individual computation. They do not prove that the recursion is
backward stable in floating-point arithmetic: that stronger claim
requires bounds on $E_i$ and $r_0$ for the implemented recurrences.
Accurate residual evaluation is particularly important when the
off-diagonal sums have substantial cancellation.

\section{Numerical experiments}
\label{sec:comparison}
We compare five ways to solve the same equation: entrywise recursion, cached bandwise
correction, simultaneous correction, Picard iteration, and projection iteration.
Table~\ref{tab:BW-methods} gives the work for the finite methods and the asymptotic bounds
for the two iterations.

For each tuple, we initialized MATLAB's \texttt{twister} generator
once, using seed $42$ for Table~\ref{tab:timings} and seed $43$ for
Figures~\ref{fig:band-errors} and~\ref{fig:error-ratios}.
For each input matrix, we first drew the $n$ diagonal variates with
\texttt{rand(n,1)}, then drew a full array with \texttt{randn(n,n)}
and retained its strictly upper triangular part.
The accompanying archive contains the input matrices, the individual
timing runs, and the error histories used to produce the figures.

\begin{table}[hbtp]%[htbp]
	\centering
	\small
	\renewcommand{\arraystretch}{1.15}
	\setlength{\tabcolsep}{4pt}
	\caption{Methods for computing the Wasserstein mean on $\T_n$.}
	\label{tab:BW-methods}
	\begin{tabular}{@{}
			>{\raggedright\arraybackslash}p{0.20\linewidth}
			>{\raggedright\arraybackslash}p{0.18\linewidth}
			>{\raggedright\arraybackslash}p{0.26\linewidth}
			>{\raggedright\arraybackslash}
			p{\dimexpr0.36\linewidth-6\tabcolsep\relax}
			@{}}
		\toprule
		\textbf{Method}
		& \textbf{Initialization}
		& \textbf{Guarantee}
		& \textbf{Complexity or convergence rate}
		\\
		\midrule
		
		Entrywise recursion
		& No initial iterate
		& Evaluation on $n-1$ superdiagonals
		& $O(mn^3)$ operations;
		$O(mn^2)$ storage.
		\\
		\addlinespace
		
		Bandwise normalized correction
		& $\diag X^{(0)}=D_*$
		& At most $n-1$ stages
		& $O(mn^4)$ operations with full residual evaluations;
		$O(mn^3)$ with cached bandwise evaluation.
		\\
		\addlinespace
		
		Simultaneous normalized correction
		& $\diag X_0=D_*$
		& At most $n-1$ sweeps
		& $O(mn^4)$ operations with full residual evaluations.
		\\
		\addlinespace
		
	   Picard iteration
		& Any $X_0\in\T_n$
		& Global convergence
		& $\|X_k-X_*\|=O(r^k)$
		for every $\rho_L<r<1$.
		\\
		\addlinespace
		
		Projection iteration
		& Any $Z_0\in\T_n$
		& Global convergence
		%finite termination for proportional active input diagonals
		& For $\rho_P>0$,
		\newline
		$\|Z_k-X_*\|=O(k^{n-2}\rho_P^k)$.
		\newline
		If $\rho_P=0$, finite termination.
		\\
		
		\bottomrule
	\end{tabular}
	
	\medskip
	\begin{minipage}{\linewidth}
		\footnotesize
		Here $X_*=\W(\w;\A)$ and $D_*=\diag X_*$.
		The spectral factors are
		\[
		\rho_L=\max\left\{\frac12,\max_{p<q}\lambda_{pq}\right\},
		\qquad
		\rho_P=\max_{p<q}\kappa_{pq},
		\qquad
		0\le\rho_P<\rho_L<1,
		\]
		where an empty maximum is interpreted as zero.
		The convergence estimates hold as $k\to\infty$ in any fixed
		matrix norm. In particular, the projection iteration also satisfies
		$\|Z_k-X_*\|=O(q^k)$ for every $\rho_P<q<1$.
		
		The $O(mn^4)$ bounds count total arithmetic operations over
		at most $n-1$ complete evaluations of $\mathcal F_L$, each costing
		$O(mn^3)$. In the bandwise method, retaining completed root
		superdiagonals and computing only the current band reduces
		the total cost to $O(mn^3)$.
	\end{minipage}
\end{table}

\subsection{Stopping rules and accuracy measures}
All methods use the prescribed output diagonal $D_*=\diag(d_p)$.
The entrywise method constructs the answer from it; the other four
start there. The finite methods execute all $n-1$ bands, stages, or
sweeps, even if a residual is already small; for $n=1$ there is no
off-diagonal update. Finite termination refers to exact arithmetic.
Both asymptotic methods stop at the first iterate satisfying
\begin{equation}\label{eq:numerical-residual}
 \operatorname{res}(Y)=
 \frac{\|Y-\FL(Y)\|_{\mathrm F}}{\max\{1,\|Y\|_{\mathrm F}\}}
 \le\varepsilon.
\end{equation}
The initial residual is tested before the first update; reaching
the maximum update count without meeting this criterion is
recorded as nonconvergence. Reference error and successive-iterate
differences are not stopping criteria.

For an exact or separately computed reference $X_{\mathrm{ref}}$, put
\begin{equation}\label{eq:numerical-reference-error}
 \operatorname{err}(Y)=
 \frac{\|Y-X_{\mathrm{ref}}\|_{\mathrm F}}
      {\max\{1,\|X_{\mathrm{ref}}\|_{\mathrm F}\}}.
\end{equation}
Without an exact solution, the experiments below use the entrywise
double-precision output as a reference. This measures agreement
with that output, not a certified forward error. In particular,
its zero reference error is true by construction.

\subsection{Timing comparison}\label{sect:tests}
We generated four matrices of order $120$ using MATLAB's \texttt{twister} generator with seed $42$.
The diagonal entries are log-uniform on $[0.5,2]$; the strictly upper triangular entries are independent normal variables with mean zero and standard deviation $0.2$.
We measured the times in Table~\ref{tab:timings} on a computer
running 64-bit Windows~11 Home (build~26300), with an Intel
Core i5-1135G7 processor (2.40~GHz, four physical cores, eight
logical processors) and 12~GiB of RAM. We used MATLAB R2025b
with a limit of four computational threads.
All five methods used this tuple with weights $(0.4,0.3,0.2,0.1)$.
The entrywise recursion constructs the prescribed diagonal $D_*$; the other methods start at $D_*$.
Each finite method completes $119$ bands, stages, or sweeps. Both iterations test the common scaled residual against $10^{-12}$, with a cap of $2000$ updates.
Table~\ref{tab:timings} reports median elapsed times over five runs following one warm-up per method. The order of the methods was rotated between runs; optional histories were disabled.
\begin{table}[tbp]\centering\small
	\caption{Five methods on the same four matrices of order $120$. Times are in seconds.}\label{tab:timings}
	\begin{tabular}{@{}lrlrrrr@{}}\toprule
		Method & Updates & Unit & \shortstack{Solver\\time (s)} & \shortstack{Total\\time (s)} & \shortstack{Scaled\\residual} & \shortstack{Reference\\error}\\\midrule
		Entrywise & 119 & bands & 0.01913 & 0.03211 & $2.161\times 10^{-16}$ & $0$\\
		Bandwise & 119 & stages & 0.02181 & 0.03488 & $2.233\times 10^{-16}$ & $3.077\times 10^{-16}$\\
		Simultaneous & 119 & sweeps & 1.565 & 1.578 & $1.993\times 10^{-16}$ & $5.069\times 10^{-16}$\\
		Picard & 87 & updates & 1.142 & 1.142 & $9.389\times 10^{-13}$ & $3.719\times 10^{-12}$\\
		Projection & 12 & updates & 0.1631 & 0.1632 & $7.511\times 10^{-13}$ & $1.514\times 10^{-12}$\\
		\bottomrule\end{tabular}\end{table}
Solver time includes the residual evaluations needed for stopping. Total time also includes final diagnostics and the comparison with the entrywise reference. Neither includes reference construction or file export.
With the same residual test, Picard took 87 updates and projection took 12. The reference error measures agreement with the entrywise result; its zero value for that method is by construction.

%% End of paper_results/timing.tex

%% \input{paper_results/figures.tex}

\subsection{Convergence on successive superdiagonals}\label{sec:bandconvergence}
\begin{figure}[tbp]\centering\includegraphics[width=\linewidth]{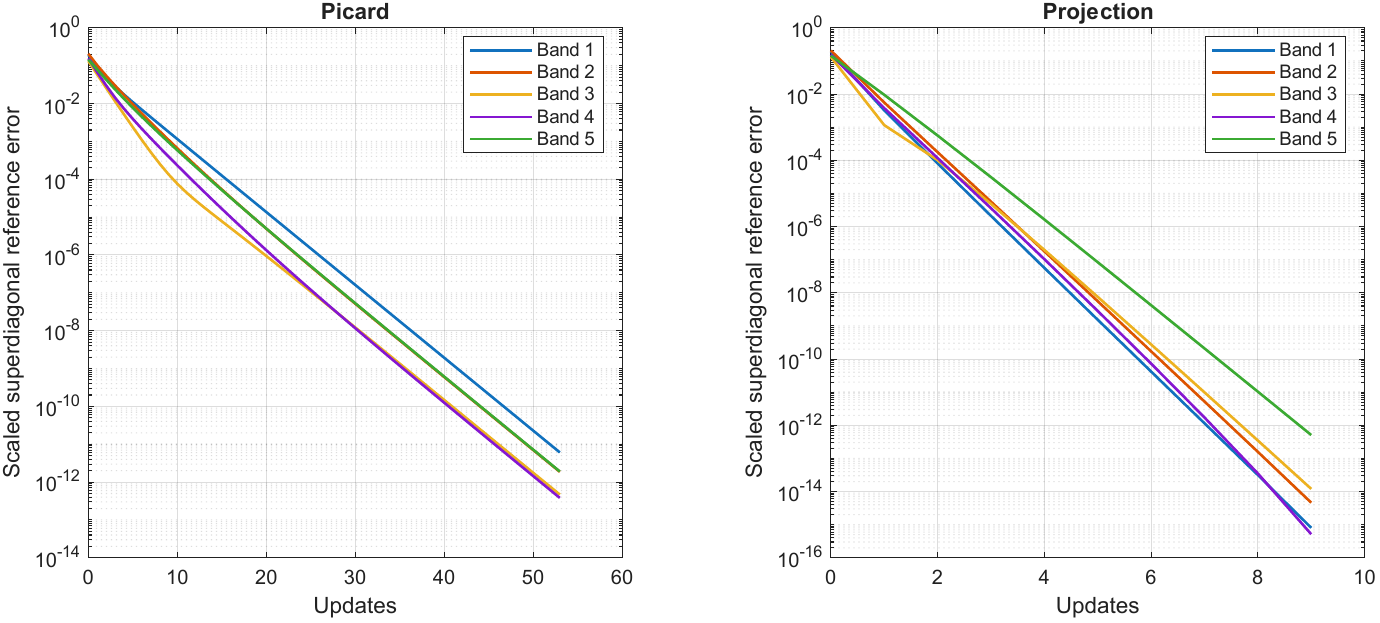}
	\caption{Scaled reference errors on each superdiagonal: Picard (left) and projection (right).}\label{fig:band-errors}\end{figure}

\begin{figure}[tbp]\centering\includegraphics[width=\linewidth]{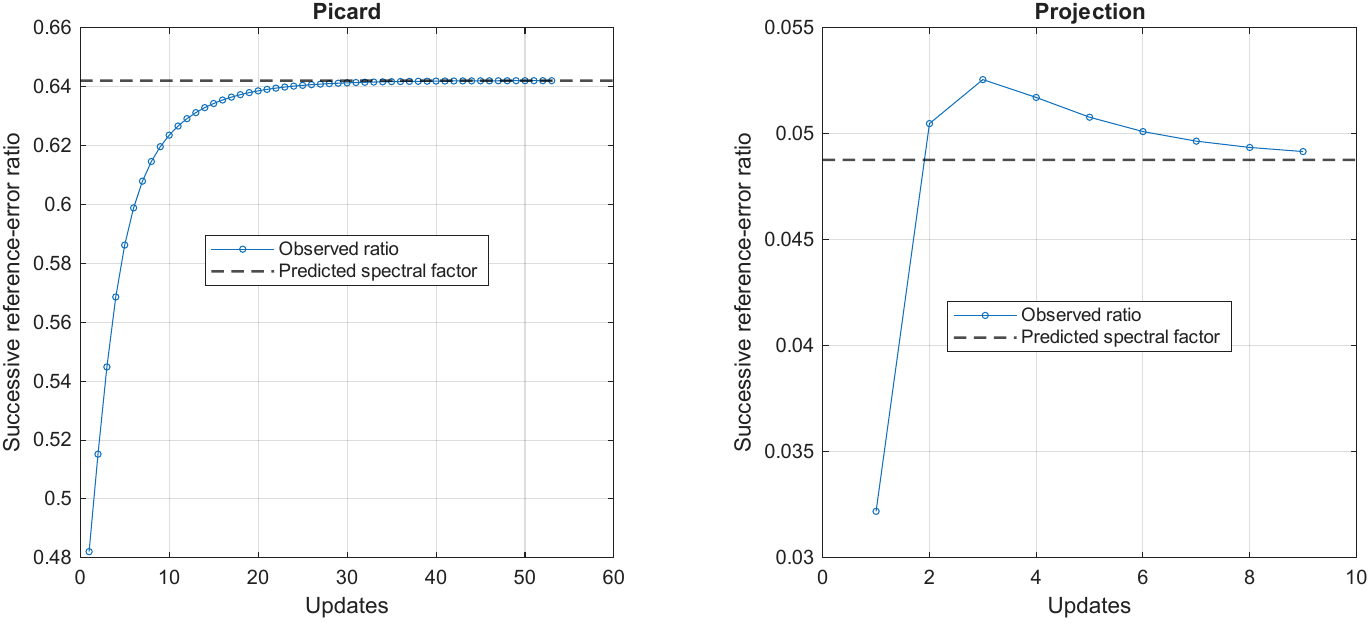}
	\caption{Successive whole-matrix reference-error ratios and predicted spectral factors: Picard (left) and projection (right).}\label{fig:error-ratios}\end{figure}

For the convergence plots we generated a separate tuple of four matrices of order six, using seed $43$, the distributions of Section~\ref{sect:tests}, and weights $(0.1,0.2,0.3,0.4)$. Both iterations start at $D_*$ and use the same residual test as in Table~\ref{tab:timings}.
Let $b_r(Y)$ collect the entries on superdiagonal $r$, and let $X_{\rm ref}$ be the entrywise result for this tuple. Figure~\ref{fig:band-errors} tracks the five errors
\[ e_{k,r}=\frac{\|b_r(Y_k-X_{\rm ref})\|_2}{\max\{1,\|b_r(X_{\rm ref})\|_2\}},\qquad 1\le r\le5. \]
The diagonal is prescribed at initialization, so it contributes no error. The vertical axis is logarithmic; exact zeros are omitted.
Figure~\ref{fig:error-ratios} instead uses the whole-matrix reference error $e_k=\|Y_k-X_{\rm ref}\|_{\rm F}/\max\{1,\|X_{\rm ref}\|_{\rm F}\}$. We plot $e_k/e_{k-1}$ only when both errors exceed $100\epsilon_{\rm mach}$.
The horizontal lines give the spectral factors on the prescribed diagonal fiber: $\max_{p<q}\lambda_{pq}\approx 0.642086$ for Picard and $\max_{p<q}\kappa_{pq}\approx 0.048771$ for projection.
Picard met the residual tolerance after 53 updates and projection after 9. The spectral factors bound asymptotic root rates; an individual successive-error ratio need not equal the corresponding factor.

%% END of paper_results/figures.tex

\subsection{Accuracy against a known solution}\label{sec:known}
To test forward accuracy independently of any solver, choose $R_i\in\T_n$ and weights
$\w\in\Delta_m$, and set
\begin{equation}\label{eq:manufacture}
 X_{\rm true}=\sum_i w_iR_i,\qquad A_i=R_i^2 X_{\rm true}^{-1}.
\end{equation}
The matrices $A_i$ have positive diagonals. Since $A_iX_{\rm true}=R_i^2$, their principal roots are precisely $R_i$. Theorem~\ref{thm:existence} therefore identifies $X_{\rm true}$ as the mean. This gives independent references for both outputs of Algorithm~\ref{alg:entry}.

For a reproducible noncommuting test, take $\w=(1/4,1/2,1/4)$ and
\[
\begin{aligned}
 R_1&=\diag(1/2,1,3/2)+E_{12}, & R_2&=I_3+E_{23},\\
 R_3&=\diag(3/2,1,1/2)+E_{13}, &
 X_{\rm true}&=I_3+\tfrac14 E_{12}+\tfrac12 E_{23}+\tfrac14 E_{13}.
\end{aligned}
\]
Equation~\eqref{eq:manufacture} gives the following test matrices:
\[
\begin{aligned}
 A_1&=\tfrac1{32}\begin{bmatrix}8&46&-25\\0&32&-16\\0&0&72\end{bmatrix},\qquad
 A_2=\tfrac18\begin{bmatrix}8&-2&-1\\0&8&12\\0&0&8\end{bmatrix},\\
 A_3&=\tfrac1{32}\begin{bmatrix}72&-18&55\\0&32&-16\\0&0&8\end{bmatrix}.
\end{aligned}
\]
The weights and all entries of $A_i$, $R_i$, and $X_{\rm true}$ are dyadic rationals
exactly representable in double precision. Moreover, $[A_1,A_2]_{12}=3/16$, so this
test does not reduce to the commuting case. For other manufactured examples, rounding
$R_i^2X_{\rm true}^{-1}$ can change the mean. A forward-error test must then use a
reference for the rounded matrices actually supplied to the solver.

This example also tests the spectral factors without computing a numerical derivative.
Since $D_*=I_3$, formula~\eqref{proj:profiles} gives $\kappa_{pq}=2\lambda_{pq}-1$.
Substituting the three input diagonals into~\eqref{proj:kappa-variance} yields
\[
 \kappa_{12}=\kappa_{23}=\tfrac1{30},\qquad \kappa_{13}=\tfrac18.
\]
Thus the two predicted factors on the prescribed diagonal fiber are $9/16$ for Picard and
$1/8$ for projection. Both can be checked from the same data used for the forward-error
test.

\paragraph{Code and data availability.}
The MATLAB code, input matrices, raw timings for
Table~\ref{tab:timings}, and error histories for
Figures~\ref{fig:band-errors} and~\ref{fig:error-ratios}
are available at \url{https://doi.org/10.5281/zenodo.24651313}.

\section{Concluding remarks}
\label{sec:discussion}

For dense triangular data, the direct recursion computes the mean and the auxiliary roots
in the same pass. When only a leading block is available, retaining its roots allows the
next column to be appended in $O(mn^2)$ work at order $n$. For the two iterations, the input diagonals and the weights determine both spectral
factors before the first update. These factors predict asymptotic
decay, whereas the residual and the stored roots provide information about the accuracy of
an individual computation.

A remaining numerical question is how large the defects $E_i=\widehat
R_i^{\,2}-A_i\widehat X$ and $r_0=\widehat X-\sum_iw_i\widehat R_i$ can become in
floating-point elimination. Theorem~\ref{thm:backward} converts bounds on these defects
into bounds on input perturbations. Obtaining useful estimates when the signed dot
products in~\eqref{eq:hdef} nearly cancel would be a step toward a stability theory for
the direct algorithm. A separate question is whether the algebraic mean on $\T_n$ admits a
variational characterization.

\appendix
\section{Explicit formulas and illustrative examples} \label{sec:examples}

\subsection{The two-variable interpolation}

For two inputs there is a formula that requires no recursion. It also gives a family of
multivariate problems with a prescribed mean: all inputs may be chosen on the same
interpolation curve.

\begin{proposition}\label{thm:two}
Let $A,B \in \T_n$, $0 \le t \le 1$, and put $C = A^{-1} \# B$. Then
\begin{align}
 A \diamond_t B
 & := \W((1-t,t); A, B) \notag \\
 & = ((1-t) I_n + t C) A ((1-t) I_n + t C) \label{eq:twofact} \\
 & = (1-t)^2 A + t^2 B + t(1-t) \bigl[ (AB)^{1/2} + (BA)^{1/2} \bigr] \label{eq:twoexpanded} \\
 & = A^{-1/2} \bigl[ (1-t) A + t (A^{1/2} B A^{1/2})^{1/2} \bigr]^{2} A^{-1/2}. \label{eq:twoexpanded-2}
\end{align}
\end{proposition}

\begin{proof}
The Riccati characterization gives $CAC=B$. Put $T=(1-t)I_n+tC$ and $X=TAT$. The matrix $T$ has positive diagonal and commutes with $C$. Direct multiplication gives
\[
 (AT)^2=AX,\qquad (CAT)^2=BX.
\]
Both $AT$ and $CAT$ are upper triangular with positive diagonal, so they are the principal roots of $AX$ and $BX$. Hence
\[
 (1-t)(AX)^{1/2}+t(BX)^{1/2}
 =((1-t)I_n+tC)AT=TAT=X.
\]
Uniqueness proves~\eqref{eq:twofact}.
Moreover, $(AC)^2=AB$ and $(CA)^2=BA$, so their principal roots are $AC$ and $CA$. Expanding $TAT$ proves \eqref{eq:twoexpanded}.
Finally, by~\eqref{eq:sharp},
\[
 C=A^{-1/2}(A^{1/2}BA^{1/2})^{1/2}A^{-1/2}.
\]
Thus $(A^{1/2}BA^{1/2})^{1/2}=A^{1/2}CA^{1/2}$, and the
right-hand side of~\eqref{eq:twoexpanded-2} becomes
\[
 A^{-1/2}(A^{1/2}TA^{1/2})^2A^{-1/2}=TAT.
 \]
\end{proof}

The binary formula also provides exact multivariate validation data. Write $T(t)=(1-t)I_n+tC$, $\gamma(t)=T(t)AT(t)$, and $\bar t=\sum_iw_it_i$ with $t_i\in[0,1]$. Then
\begin{equation}\label{eq:curvebary}
 \W(\w;\gamma(t_1),\ldots,\gamma(t_m))=\gamma(\bar t).
\end{equation}
Indeed the $T(t_i)$ commute, so $D_i=T(t_i)T(\bar t)^{-1}$ satisfies $D_i\gamma(\bar t)D_i=\gamma(t_i)$. The principal root of $\gamma(t_i)\gamma(\bar t)$ is therefore $D_i\gamma(\bar t)$. Its weighted sum equals $\gamma(\bar t)$ since $\sum_iw_i D_i=I_n$.

\subsection{\texorpdfstring{The mean on $\T_2$ and $\T_3$}{The mean on UT2 and UT3}}
We describe the mean on $\T_3$. The formula on $\T_2$ follows by restricting to a consecutive
$2\times2$ principal block.

Write
\[
 A_i=\begin{bmatrix}a_{i,1}&u_i&v_i\\0&a_{i,2}&z_i\\0&0&a_{i,3}\end{bmatrix},
 \qquad
 X=\begin{bmatrix}d_1&x_{12}&x_{13}\\0&d_2&x_{23}\\0&0&d_3\end{bmatrix}.
\]
The diagonal entries are given by~\eqref{eq:diagonalnotation}, and \eqref{eq:direct} gives $x_{12}$ and $x_{23}$. Define
\begin{align*}
 r_{i,12}&=\frac{a_{i,1}x_{12}+u_id_2}{b_{i,1}+b_{i,2}},\\
 r_{i,23}&=\frac{a_{i,2}x_{23}+z_id_3}{b_{i,2}+b_{i,3}}.
\end{align*}
The remaining entry is
\begin{equation}\label{eq:UT3}
 x_{13}=\frac1{\theta_{13}}\sum_iw_i
 \frac{v_id_3+u_ix_{23}-r_{i,12}r_{i,23}}{b_{i,1}+b_{i,3}}.
\end{equation}
The terms $u_ix_{23}$ and $r_{i,12}r_{i,23}$ are precisely the contributions through the
intermediate index $2$. They disappear if one first restricts the inputs to indices $1,3$.

\begin{example}\label{ex:worked}
Take $w_1=w_2=1/2$ and
\[
 A_1=\begin{bmatrix}1&2&3\\0&4&1\\0&0&9\end{bmatrix},\qquad
 A_2=\begin{bmatrix}4&-1&2\\0&1&3\\0&0&4\end{bmatrix}.
\]
The diagonal step gives $(s_1,s_2,s_3)=(3/2,3/2,5/2)$ and
$(d_1,d_2,d_3)=(9/4,9/4,25/4)$. Then   $x_{12}=9/16$ and $x_{23}=19/8$. The first-superdiagonal entries of the two root matrices are
\[
 (r_{1,12},r_{1,23})=(9/8,3/2),\qquad
 (r_{2,12},r_{2,23})=(0,13/4).
\]
Equation~\eqref{eq:UT3} gives $x_{13}=85/32$. Thus
\begin{equation}\label{eq:workedX}
 X=\begin{bmatrix}9/4&9/16&85/32\\0&9/4&19/8\\0&0&25/4\end{bmatrix}.
\end{equation}
The complete auxiliary roots are
\[
 R_1=\begin{bmatrix}3/2&9/8&87/32\\0&3&3/2\\0&0&15/2\end{bmatrix},\quad
 R_2=\begin{bmatrix}3&0&83/32\\0&3/2&13/4\\0&0&5\end{bmatrix}.
\]
These matrices satisfy $R_i^2=A_iX$ and $(R_1+R_2)/2=X$ in exact arithmetic.
\end{example}

\section*{Acknowledgments}

The authors declare no conflicts of interest and have contributed equally to this work. ChatGPT (OpenAI) was used to assist with manuscript preparation, reviewing mathematical arguments, and developing and checking computational implementations. The authors assume responsibility for all content.

\end{document}